\documentclass[11pt,a4paper]{amsart}
\usepackage[T1]{fontenc}
\usepackage{lmodern,amsmath,amssymb,amsthm,mathtools,mathrsfs}
\usepackage[margin=28mm]{geometry}
\usepackage{microtype,xcolor}
\usepackage{comment}
\usepackage[colorlinks=true,linkcolor=blue,citecolor=blue,urlcolor=blue]{hyperref}
\allowdisplaybreaks
\newtheorem{proposition}{Proposition}[section]
\newtheorem{lemma}[proposition]{Lemma}
\newtheorem{corollary}[proposition]{Corollary}
\newtheorem{theorem}[proposition]{Theorem}
\theoremstyle{definition}
\newtheorem{definition}[proposition]{Definition}
\theoremstyle{remark}
\newtheorem{remark}[proposition]{Remark}
\numberwithin{equation}{section}
\newcommand{\R}{\mathbb R}
\newcommand{\C}{\mathbb C}
\newcommand{\Dnu}{\mathcal D_\nu}
\newcommand{\Dzero}{\mathcal D_0}
\newcommand{\Lorb}{\mathbf L}
\newcommand{\Dom}{\operatorname{Dom}}
\newcommand{\supp}{\operatorname{supp}}

\newcommand{\ind}{\mathbf 1}
\newcommand{\dd}{\,d}
\newcommand{\norm}[1]{\left\|#1\right\|}
\newcommand{\Op}{\operatorname{Op}}

\begin{document}
\title[{Strichartz estimates
for the massless Dirac--Coulomb equation}]{Strichartz estimates\\
for the massless Dirac--Coulomb equation}
\author{}
\date{}

\author{Federico Cacciafesta}
\address{Federico Cacciafesta: 
Dipartimento di Matematica, Universit\'a degli studi di Padova, Via Trieste, 63, 35131 Padova PD, Italy}
\email{federico.cacciafesta@unipd.it}

\author{Elena Danesi}
\address{Elena Danesi: DISMA, Politecnico di Torino,  Corso Duca degli Abruzzi, 24, 10129 Torino TO, Italy
}
\email{elena.danesi@polito.it}

\author{Yansen Xiong}
\address{Department of Mathematics, Beijing Institute of Technology, Beijing 100081}
\email{xiong\_yansen@bit.edu.cn}

\author{Junyong Zhang}
\address{Department of Mathematics, Beijing Institute of Technology, Beijing 100081}
\email{zhang\_junyong@bit.edu.cn}



\thanks{%
The authors are partially supported by the Gruppo Nazionale per l'Analisi Matematica, la Probabilit\`{a} e le loro Applicazioni (GNAMPA), Project CUP E53C25002010001 and by National Natural Science Foundation of China (12171031) and Beijing Natural Science Foundation(1242011)}%

\begin{abstract}
\begingroup
We establish global Strichartz estimates without angular regularity loss for the three-dimensional massless Dirac-Coulomb equation in the full subcritical regime $|\nu|<1$. This removes a major limitation of the previously known generalized Strichartz estimates (see \cite{CSZ, Danesi}) and recovers the ordinary mixed-norm theory within a sharp charge-dependent range of exponents. We show that the obstruction to the full wave-admissible range is entirely confined to the lowest angular channels. Our approach combines a logarithmic gauge construction with angular momentum localization to overcome the long-range nature of the Coulomb potential and obtain estimates uniform at high angular momentum.
\par
\endgroup
\end{abstract}

\maketitle

\section{Introduction and main results}
\label{sec:introduction}

We consider the 3D initial-value problem
\begin{equation}\label{diraccoul}
 \begin{cases}
 i\partial_tu(t,x)= \Dnu u(t,x), & (t,x)\in\R\times\R^3,\\
 u(0,x)=u_0(x), & u_0:\R^3\to\C^4,
 \end{cases}
\end{equation}
where $u$ takes values in $\C^4$, $\nu\in\R$ satisfies $|\nu|<1$, and
\begin{equation}\label{eq:diracdef}
  \Dnu:=\mathcal{D}_0-\frac{\nu}{|x|}I_4,
 \qquad \mathcal{D}_0:=-i\sum_{j=1}^3\alpha_j\partial_j,
 \qquad \alpha_j:=\begin{pmatrix}0&\sigma_j\\\sigma_j&0\end{pmatrix}.
\end{equation}
Here the Pauli matrices are
\begin{equation}\label{sigma}
\sigma_1=\begin{pmatrix}0&1\\1&0\end{pmatrix},\qquad
 \sigma_2=\begin{pmatrix}0&-i\\i&0\end{pmatrix},\qquad
\sigma_3=\begin{pmatrix}1&0\\0&-1\end{pmatrix}.
\end{equation}
Throughout this paper $\Dnu$ denotes the distinguished self-adjoint realization on $L^2(\R^3;\C^4)$ (see Subsection~\ref{subdistSA}).

\begingroup
The dispersive properties of Dirac equations with external
potentials have been extensively investigated, mainly through
resolvent estimates, smoothing estimates and virial identities;
we refer, among others, to \cite{DF1,DF2,BDF,erdgreen}.
Endpoint Strichartz estimates involving additional angular
regularity have been obtained in \cite{CD,DO}.

A particularly challenging problem is to establish dispersive
estimates in the presence of {\em scaling-critical} electromagnetic
potentials, that is that exhibit the same homogeneity of the massless Dirac operator. Two fundamental models in this context are the
{\em Aharonov--Bohm} magnetic potential and the {\em Coulomb} electric
potential. For the former, we refer to \cite{CF,CYZ,CDYZ}
for local smoothing, generalized Strichartz and dispersive
estimates in the massless case (see also \cite{CDS} and \cite{CDYZmassive} for recent developments in the massive case).

Despite their common scaling-critical character, the two
models present substantially different analytical difficulties.
In the Aharonov--Bohm case, the square of the Dirac
differential expression is diagonal, and the radial
equations reduce to Bessel-type equations. Although the
singular angular channel requires particular care, this
structure allows one to exploit classical identities and
integral representations of Bessel functions in the
analysis of the propagator.
In contrast, squaring the Dirac--Coulomb operator produces
a coupled system with long-range first-order terms, and
its generalized eigenfunctions are expressed in terms of
confluent hypergeometric functions.
These features make the analysis of the Coulomb flow
substantially more delicate and and motivate the different approach developed in this paper. Previous investigations of the massless Dirac--Coulomb
equation have led to local smoothing estimates \cite{CS},
uniform asymptotic estimates for the generalized
eigenfunctions \cite{CSZ}, and generalized Strichartz
estimates involving an angular $L^2$ norm \cite{CSZ,Danesi}.
The main purpose of the present paper is to overcome this
angular regularity limitation and establish Strichartz
estimates in the ordinary mixed spaces $L^p_tL^q_x$,
at the scaling regularity, for general spinors and
throughout the full subcritical regime $|\nu|<1$.

\par
\endgroup
\medskip

\subsection{Main results}
Before presenting our main result, we introduce some notation.
We use the Fourier transform with negative exponential and
no normalization factor, both in space and in time.
We denote by $|D|=(-\Delta)^{1/2}$ the Fourier multiplier
with symbol $|\xi|$, acting componentwise on spinors, 
whereas $|\Dnu|$ denotes the modulus of the
Coulomb operator defined by
spectral calculus.  We use the shorthand
\[
 L^p_tL^q_x=L^p(\R;L^q(\R^3;\C^4))
\]
for the standard mixed space--time spaces. For a measurable
set $A\subset\R^3$, we similarly write
$L^p_tL^q_x(A)=L^p(\R;L^q(A;\C^4))$.
For $s\ge0$, the standard homogeneous Sobolev norm is
\[
 \norm f_{\dot H^s}=\norm{|D|^sf}_{L^2}.
\]

\begin{theorem}[Strichartz estimates]\label{thm:s1-mixed}
\label{thm:s1-L4}
Let $|\nu|<1$. If
\begin{equation}\label{eq:s1-finite-range}
 2<q<\infty,\qquad 2<p<\infty,\qquad
 \frac1q+\frac1p\le\frac12,\qquad q<q_\nu,
\end{equation}
where 
\begin{equation}\label{eq:s1-critical-r}
 q_\nu=\begin{cases}3/(1-\gamma_\nu),&\nu\ne0,\\
 \infty,&\nu=0, \end{cases}
 \qquad \gamma_\nu=\sqrt{1-\nu^2},
\end{equation}
then every $f\in\Dom(|\Dnu|^s)$ satisfies
\begin{equation}\label{eq:s1-mixed-spectral}
 \norm{e^{-it\mathcal{D}_\nu}f}_{L^p_tL^q_x}
 \le C_{\nu,p,q}\norm{|\Dnu|^sf}_{L^2},\qquad s=\frac32-\frac1p-\frac3q.
\end{equation}
\end{theorem}

\begin{remark}
By Proposition~\ref{prop:sobolev-comparison},
whenever the scaling exponent satisfies $0\le s\le1$,
estimate \eqref{eq:s1-mixed-spectral} implies
\begin{equation}\label{eq:s1-mixed-ordinary}
 \norm{e^{-it\Dnu}f}_{L^p_tL^q_x}
 \le C_{\nu,p,q}\norm f_{\dot H^s},
 \qquad f\in L^2\cap\dot H^s.
\end{equation}
\end{remark}

\begin{remark}[Comparison with generalized Strichartz estimates]

The earlier estimates of \cite{CSZ,Danesi} control solutions
in spaces with an $L^2$ norm in the angular variable, such as
$L^p_tL^q_{r^2\dd r}L^2_\omega$. 
For $q>2$, angular $L^2$ control does not directly give the
ordinary $L^q_x$ norm for general data; passing between them
by angular Sobolev embedding costs angular derivatives.
Theorem~\ref{thm:s1-mixed} gives ordinary
$L^p_tL^q_x$ estimates without angular regularity throughout
the finite wave-admissible range \eqref{eq:s1-finite-range}.
\end{remark}

\begin{remark}[High angular channels]
\label{rem:s6-projected}
Let $K$ be the Dirac angular operator in \eqref{eq:angular-operators},
and set $P_{\ge2}=\ind_{[2,\infty)}(|K|)$. If
$f=P_{\ge2}f$, the estimate
\eqref{eq:s1-mixed-spectral} holds for every $2<p,q<\infty$
with $1/p+1/q\le1/2$, without the restriction $q<q_\nu$.
\begingroup
Indeed, the generalized eigenfunctions have leading power
$|x|^{\gamma_\kappa-1}$, where
$\gamma_\kappa=\sqrt{\kappa^2-\nu^2}$; see
\eqref{eq:frobenius}. This power is positive for $|\kappa|\ge2$,
whereas for $|\kappa|=1$ and $0<|\nu|<1$ it is negative.
The assertion follows from the proof of
Theorem~\ref{thm:s1-mixed}, using the Dirac-nonradial
clause of \cite[Theorem~2]{Danesi} for the remaining
finitely many low angular channels, without the
restriction $q<q_\nu$; all other steps are unchanged.
\par
\endgroup
\end{remark}

\begin{remark}
Theorem~\ref{thm:s1-mixed} covers the full subcritical range
$|\nu|<1$, without the additional restriction
$|\nu|<\sqrt{15}/4$ appearing in the unrestricted part of
\cite[Theorem~2]{Danesi}. The admissible spatial range depends
on the charge through the condition $q<q_\nu$.

For $0<|\nu|<1$, this spatial restriction $q<q_\nu$ is sharp.
Indeed, Proposition~\ref{prop:s1-spatial-obstruction}
constructs a datum in a lowest angular channel whose evolution fails to belong to $L^q_{\mathrm{loc}}(\R^3)$ for almost every time whenever
$q\ge q_\nu$; this phenomenon was already noted in the case of the Aharonov-Bohm magnetic field in \cite{CDYZ}. In particular, the estimate for
$(p,q)=(4,4)$ holds precisely when $|\nu|<\sqrt{15}/4$,
and fails for $\sqrt{15}/4\le|\nu|<1$.
\end{remark}

%\textcolor{red}{maybe we can remove this last remark!}
%\begin{remark}[Critical charge]
%At the critical charge $|\nu|=1$, the exponent of the lowest
%angular channels becomes $\gamma_1=0$, and the low-channel
%argument of Section~\ref{sec:completion} does not cover the
%remaining spatial range $2<q<3$. After projecting away these
%channels, however, $\gamma_\kappa\ge\sqrt3$, and both the
%eigenfunction bounds of \cite{CSZ} and the nonradial
%generalized estimates of \cite{Danesi} include the critical
%charge. Extending our projected ordinary mixed-norm estimate
%to $|\nu|=1$ would require verifying the high-angular and
%compact-region inputs for the critical realization; we do
%not assert that extension here.
%\end{remark}

\subsection{Outline of the proof}
\begingroup
Let us briefly describe the main ideas of the proof.
Our approach is based on establishing Strichartz estimates
at fixed Coulomb spectral frequency, with constants uniform
in the angular momentum. The crucial point is to obtain
these estimates directly in the full spatial norm, rather
than deducing them from angularly averaged estimates at the
expense of angular regularity. To this end, we introduce
a conic gauge construction to compensate for the long-range
Coulomb interaction. The key observation is that the angular
structure of the resulting error terms, combined with the
rapid decay of high angular modes in the interior region,
allows us to control these terms uniformly in the angular
momentum.
More precisely, for $0<a<b<\infty$, let
\begin{equation}\label{introg}
 g=\ind_{[a,b]}(|\Dnu|)g
   =\ind_{[L/2,2L]}(|K|)g,\qquad L\gg1,
 \qquad u(t)=e^{-it\Dnu}g.
\end{equation}
Theorem~\ref{prop:s5-high-all} establishes the estimate
\begin{equation}\label{eq:s1-block}
 \norm u_{L^p_tL^q_x}\le C_{\nu,a,b,p,q}\norm g_{L^2},
 \qquad 2<p,q<\infty,\quad \frac1p+\frac1q\le\frac12,
\end{equation}
with a constant independent of $L$.

The starting point is Proposition~\ref{prop:s3-main-input},
which provides uniform local-energy bounds
\begin{equation}\label{intro-LE}
 \norm{u}_{L^2_tL^2_x(R\le |x|<2R)}
 \lesssim R^{1/2}\norm g_{L^2},\qquad R\ge1,
\end{equation}
together with rapid smallness of high angular modes
in the interior region:
\begin{equation}\label{RIS}
 \norm{u}_{L^2_tL^2_x(|x|<2cL)}
 \le C_NL^{-N}\norm g_{L^2},\qquad N\ge0.
\end{equation}
The difficulty in exploiting these estimates through a
perturbative argument is that the Coulomb forcing lies
precisely at the threshold at which the dyadic summation
in the dual local-energy space fails.

To overcome this difficulty, we separate the solution into
an off-characteristic component, controlled by elliptic
estimates, and two components associated with the positive
and negative free energies. For each of the latter, we
construct logarithmic gauges on complementary cones that
cancel the long-range Coulomb potential at leading order.
The main novelty of the argument lies in the analysis of
the errors arising from the conic partition. Their angular
structure allows us to trade angular derivatives for
additional spatial decay: the resulting terms involve
two angular derivatives accompanied by a weight of order
$\langle x\rangle^{-3}$.
At angular scale $L$, these derivatives cost a factor $L^2$,
which is compensated by the spatial localization of high
angular modes. Indeed, the interior contribution is controlled
by \eqref{RIS}, while in the exterior region the local-energy
bound \eqref{intro-LE}, combined with the additional spatial
decay, yields the summable factor
\[
 L^2\sum_{\substack{R\gtrsim L\\R\ {\rm dyadic}}}
 R^{1/2}R^{-3}R^{1/2}
 =
 L^2\sum_{\substack{R\gtrsim L\\R\ {\rm dyadic}}}R^{-2}
 \lesssim1.
\]
The combination of additional spatial decay and centrifugal
localization is thus the key mechanism that allows us to
establish uniform Strichartz estimates without loss of
angular regularity. Applying inhomogeneous free half-wave
estimates to the gauged components and reconstructing the
original solution then yields \eqref{eq:s1-block}.

The proof is then completed 
by treating the finitely many low angular channels and
exploiting the uniformity of the high-angular estimates
to sum the angular blocks through a spherical square
function, without loss of regularity. This separates
the obstruction arising from the singularity at the origin
from the difficulties associated with high angular momentum.
In particular, the lowest angular channels alone determine
the upper bound on the spatial integrability exponent,
whose sharpness is established by an explicit counterexample.
Finally, dilation and a temporal square function allow us
to sum the Coulomb spectral scales, without invoking a
spatial square-function theorem for the distorted spectral
projections.
\par
\endgroup

\subsection{Organization}

\begingroup
In Section~\ref{sec:preliminaries} we fix the distinguished realization,
the angular and spectral conventions, and we recall the Sobolev comparisons,
and the eigenfunction bounds. In Section~\ref{sec:weighted-input}
we derive the weighted estimates used in the proof.
In Section~\ref{sec:high-angular-gauge} we prove the key uniform
high-angular estimate. In Section~\ref{sec:completion} we treat the
low channels, sums angular and spectral scales, and proves the
sharp spatial restriction. The compact-frequency calculus is ultimately proved in Appendix~\ref{app:s5-tools}.

\par
\endgroup

\section{Spectral and angular preliminaries}\label{sec:preliminaries}

We shall need two decompositions of the
Dirac--Coulomb operator and of its flow: the {\em partial waves decomposition} to separate angular momentum and to reduce to ``radial'' dynamics, and  {\em relativistic Hankel transform}, that allows to diagonalize the action of the Dirac--Coulomb operator on a fixed angular space. In this section, after introducing the necessary notations and briefly recalling the main properties of the Dirac--Coulomb operator, we introduce and review these constructions; for further details  we refer to \cite{thaller}, Section 4.6, and to \cite{CS}-\cite{CSZ}. 

\subsection{The distinguished operator and Sobolev spaces}\label{subdistSA}

As it is well understood, the Dirac--Coulomb operator given by \eqref{eq:diracdef},
initially defined on
$
 \Dom_{\min}=C_c^\infty(\R^3\setminus\{0\};\C^4),
$
is essentially self-adjoint as long as $|\nu|\leq \frac{\sqrt3}2$ and admits a distinguished self-adjoint extension for $\frac{\sqrt3}2<\nu\leq 1$, which is characterized as the self-adjoint extension
whose domain is contained in $H^{1/2}(\R^3;\C^4)$ (see
\cite[Theorem~1]{ELS}). 

The spectral norm can be compared with the ordinary homogeneous
Sobolev norm, but the two directions have different ranges.

\begin{proposition}
\label{prop:sobolev-comparison}
Let $|\nu|<1$.
For $0\le s\le1$ and $f\in L^2\cap\dot H^s$,
\begin{equation}\label{eq:forward-comparison}
 \norm{|\Dnu|^sf}_{L^2}
 \le(1+2|\nu|)^s\norm{|D|^sf}_{L^2}.
\end{equation}
Conversely, if
\begin{equation}\label{eq:reverse-range}
 0\le s\le1,\qquad
 s<\frac12+\sqrt{1-\nu^2},
\end{equation}
then every $f\in\Dom(|\Dnu|^s)$ satisfies
\begin{equation}\label{eq:reverse-comparison}
 \norm{|D|^sf}_{L^2}
 \le C_{\nu,s}\norm{|\Dnu|^sf}_{L^2}.
\end{equation}
\end{proposition}

\begin{proof}
The forward estimate follows from Hardy's inequality
for $s=1$ and interpolation for $0<s<1$.
The reverse estimate is established in
\cite[Corollary~1.8]{FMS}; see also its quadratic-form
formulation in \cite[Lemma~3.8]{MS}.
For negative charge, the conclusion follows by conjugation
with $\beta$, since $\beta\Dnu\beta=-\mathcal D_{-\nu}$
and $\beta$ commutes with $|D|$.
\end{proof}

\subsection{Partial waves and angular blocks}\label{subsec:partial-waves}

\begingroup
Let $\nabla_{\mathbb S^2}$ be the tangential gradient on the
unit sphere, acting componentwise. We use the orbital angular
momentum and the spin--orbit operator
\begin{equation}\label{eq:angular-operators}
 \Lorb=-ix\times\nabla,\qquad
 \Sigma_j=\begin{pmatrix}\sigma_j&0\\0&\sigma_j\end{pmatrix},
 \qquad J=\Lorb+\tfrac12\Sigma,\qquad
 K=\beta(\Sigma\cdot\Lorb+I_4).
\end{equation}
Here $\beta=\operatorname{diag}(I_2,-I_2)$ and $\Sigma=(\Sigma_1, \Sigma_2, \Sigma_3)$.
For $x=r\omega$, these conventions give
\begin{equation}\label{eq:angular-gradient}
 \Lorb=-i\omega\times\nabla_{\mathbb S^2},\qquad
 \Lorb^2=\nabla_{\mathbb S^2}^{*}\nabla_{\mathbb S^2}
        =-\Delta_{\mathbb S^2}.
\end{equation}
In particular, write $\sigma=(\sigma_1,\sigma_2,\sigma_3)$ for the triple
of Pauli matrices defined in \eqref{sigma}, then
\begin{equation}\label{sigma-nabla}
 \sigma\cdot\nabla
   =(\sigma\cdot\omega)
        \left(\partial_r-\frac{\sigma\cdot\Lorb}{r}\right).
\end{equation}
For $\kappa\in\mathbb Z\setminus\{0\}$, put
\begin{equation}\label{ell-k}
 j_\kappa=|\kappa|-\tfrac12,\qquad
 \mathcal I_\kappa=\{-j_\kappa,-j_\kappa+1,\ldots,j_\kappa\},
 \qquad
 \ell_\kappa=\left|\kappa+\tfrac12\right|-\tfrac12.
\end{equation}
Choose spinor spherical harmonics $\Omega_{\kappa,m}$,
$m\in\mathcal I_\kappa$, such that
\begin{align}
 (\sigma\cdot\Lorb+I_2)\Omega_{\kappa,m}
     &=-\kappa\Omega_{\kappa,m},
 &(\Lorb_3+\tfrac12\sigma_3)\Omega_{\kappa,m}
     &=m\Omega_{\kappa,m},
 \label{eq:omega-convention}\\
 (-\Delta_{\mathbb S^2})\Omega_{\kappa,m}
     &=\ell_\kappa(\ell_\kappa+1)\Omega_{\kappa,m},
 &(\sigma\cdot\omega)\Omega_{\kappa,m}
     &=-\Omega_{-\kappa,m}.
 \label{eq:omega-flip}
\end{align}
Their normalization is
\begin{equation}\label{orth}
 \int_{\mathbb S^2}\Omega_{\kappa,m}^{*}
                      \Omega_{\kappa',m'}\,\dd\omega
       =\delta_{\kappa,\kappa'}\delta_{m,m'}.
\end{equation}
A possible explicit choice is
\begin{equation}\label{omega-km-explicit}
 \Omega_{\kappa,m}=
 \frac1{\sqrt{|2\kappa+1|}}
 \begin{pmatrix}
  -\operatorname{sgn}(\kappa)
     \sqrt{|\kappa-m+\tfrac12|}\,
                  Y_{\ell_\kappa}^{m-1/2}\\[3pt]
  \sqrt{|\kappa+m+\tfrac12|}\,
                  Y_{\ell_\kappa}^{m+1/2}
 \end{pmatrix}.
\end{equation}
We now define
\begin{equation}\label{eq:angular-basis}
 \Phi_{\kappa,m}^+(\omega)
      =\binom{\Omega_{\kappa,m}(\omega)}0,\qquad
 \Phi_{\kappa,m}^-(\omega)
      =\binom0{i\Omega_{-\kappa,m}(\omega)}.
\end{equation}
\par
\endgroup
Notice that both four-spinors have $K$-eigenvalue $-\kappa$ and
$J_3$-eigenvalue $m$. For $v=(v_1,v_2)^{\mathsf T}$, let
\[
 (\mathcal A_{\kappa,m}v)(r\omega)
   =v_1(r)\Phi_{\kappa,m}^+(\omega)
    +v_2(r)\Phi_{\kappa,m}^-(\omega).
\]
For $f\in\mathscr H$, we denote by
\[
 f_{\kappa,m}(r)
 :=
 \begin{pmatrix}
 \displaystyle\int_{\mathbb S^2}
 (\Phi_{\kappa,m}^+(\omega))^*f(r\omega)\,\dd\omega\\[2mm]
 \displaystyle\int_{\mathbb S^2}
 (\Phi_{\kappa,m}^-(\omega))^*f(r\omega)\,\dd\omega
 \end{pmatrix}
\]
its two-component radial coefficient in the channel
$(\kappa,m)$. Thus
\[
 f=\sum_{\kappa,m}\mathcal A_{\kappa,m}f_{\kappa,m},
\]
with convergence in $\mathscr H$.
Then $\mathcal A_{\kappa,m}$ is an isometry from
$\mathfrak h=L^2((0,\infty),r^2\dd r;\C^2)$ onto its
partial-wave subspace, and
\begin{equation}\label{eq:angular-decomposition}
 \mathscr H
   =\bigoplus_{\kappa\ne0}\ 
      \bigoplus_{m\in\mathcal I_\kappa}
        \mathcal A_{\kappa,m}\mathfrak h,
 \qquad
 \norm f_{L^2}
   =\sum_{\kappa,m}\norm{f_{\kappa,m}}_{\mathfrak h}^2.
\end{equation}
Using \eqref{sigma-nabla} and \eqref{eq:omega-flip},
the radial differential expression of the Dirac-Coulomb operator on $\mathfrak h$ is
\begin{equation}\label{eq:physical-radial}
 d_{\nu,\kappa}=
 \begin{pmatrix}
  -\nu/r&-\partial_r+(\kappa-1)/r\\
  \partial_r+(\kappa+1)/r&-\nu/r
 \end{pmatrix}.
\end{equation}
The operator above is often referred to as {\em radial Dirac Coulomb operator}.
It is formally symmetric on
$C_c^\infty((0,\infty);\C^2)$, since
$\partial_r^*=-\partial_r-2/r$ with respect to the
measure $r^2\dd r$.
The distinguished realization reduces under
\eqref{eq:angular-decomposition}; we also write
$d_{\nu,\kappa}$ for its self-adjoint radial realization.

\subsection{The relativistic Hankel transform}\label{subsec:hankel}

We now introduce the generalized eigenfunctions of the
radial Dirac--Coulomb operator $d_{\nu,\kappa}$, corresponding
to the positive and negative branches of the spectrum.
For $\kappa\ne0$, write
$\gamma=\gamma_\kappa=\sqrt{\kappa^2-\nu^2}$ and choose
$\vartheta_{\nu,\kappa}\in\R$ such that
$
 e^{-2i\vartheta_{\nu,\kappa}}
       =\frac{\gamma-i\nu}{\kappa}.$
 For $\rho>0$ define
\begin{equation}\label{eq:normalized-coulomb-W}
 W_{\nu,\kappa}(\rho)
 =\frac{2|\Gamma(\gamma+1+i\nu)|}
        {\sqrt\pi\,\Gamma(2\gamma+1)}
   e^{\pi\nu/2+i(\rho+\vartheta_{\nu,\kappa})}
   (2\rho)^{\gamma-1}
   {}_1F_1(\gamma-i\nu,2\gamma+1,-2i\rho).
\end{equation}
Set
\begin{equation}\label{eq:normalized-energy-branches}
 \Psi_{\nu,\kappa,+}(\rho)
   =\binom{\operatorname{Im}W_{\nu,\kappa}(\rho)}
               {\operatorname{Re}W_{\nu,\kappa}(\rho)},
 \qquad
 \Psi_{\nu,\kappa,-}(\rho)
   =B\Psi_{-\nu,\kappa,+}(\rho),
 \qquad B=\operatorname{diag}(1,-1).
\end{equation}
For every $E>0$ and $\epsilon\in\{+1,-1\}$, these functions
satisfy
\[
 d_{\nu,\kappa}\Psi_{\nu,\kappa,\epsilon}(Er)
 =\epsilon E\Psi_{\nu,\kappa,\epsilon}(Er).
\]
At fixed charge $\nu$, we abbreviate them by
$\Psi_{\kappa,\epsilon}$.

Then the following result holds (see Proposition 2.3 from \cite{CS}). 

\begin{proposition}
\label{thm:spectral-input}
For every $\kappa\ne0$, let $\Psi_{\kappa,\epsilon}(Er)$
be the distinguished generalized eigenfunctions of
$d_{\nu,\kappa}$ with eigenvalues $\epsilon E$,
$\epsilon=\pm1$, $E>0$. The transform
\begin{equation}\label{eq:transform}
 (\mathcal P_\kappa v)(E)
 =\int_0^\infty H_\kappa(Er)v(r)r^2\dd r,
 \qquad
 H_\kappa(\rho)=
 \begin{pmatrix}
  \Psi_{\kappa,+}(\rho)^*\\
  \Psi_{\kappa,-}(\rho)^*
 \end{pmatrix},
\end{equation}
initially defined on radial test functions, extends to
a unitary operator
\[
 \mathcal P_\kappa:
L^2((0,\infty),r^2\dd r;\C^2)\longrightarrow
 L^2((0,\infty),E^2\dd E;\C^2).
\]
Its inverse is given by
\begin{equation}\label{eq:inverse-transform}
 (\mathcal P_\kappa^{-1}h)(r)
 =\sum_{\epsilon=\pm1}\int_0^\infty
   \Psi_{\kappa,\epsilon}(Er)h_\epsilon(E)E^2\dd E.
\end{equation}
Moreover,
\begin{equation}\label{eq:diagonalization}
 \mathcal P_\kappa d_{\nu,\kappa}\mathcal P_\kappa^{-1}
 =\operatorname{diag}(E,-E).
\end{equation}
\end{proposition}

\begin{comment}
\begin{proof}[Reference and normalization]
The partial-wave eigenfunction expansion is established in
\cite{CS,CSZ}. In the radial conventions of
\eqref{eq:physical-radial}, the positive-energy solution is
\eqref{eq:normalized-energy-branches}; it is $\sqrt{2/\pi}$
times the kernel displayed in \cite[(2.7)]{CSZ}.
The confluent hypergeometric asymptotic
\cite[Eq.~(13.7.2)]{DLMF} gives the large-radius normalization
\[
 W_{\nu,\kappa}(\rho)
   =\frac{e^{i(\rho+\nu\log(2\rho)+\delta_{\nu,\kappa})}}
          {\sqrt\pi\,\rho}
     +O_{\nu,\kappa}(\rho^{-2}),
 \qquad \delta_{\nu,\kappa}\in\R.
\]
Thus the corresponding reduced radial eigenfunctions have
the standard Lebesgue spectral normalization. Passing from
the reduced function $rv$ to the physical radial function $v$
gives the measure $E^2\dd E$ in \eqref{eq:transform}.
The negative-energy branch follows from
$d_{\nu,\kappa}B=-B d_{-\nu,\kappa}$ and has the same
normalization. For comparison, when $\nu=0$ and $\kappa=1$
the two kernels are
$\pi^{-1/2}(j_1,\pm j_0)^{\mathsf T}$, up to an overall
sign, and the statement reduces to spherical-Bessel
Plancherel.
\end{proof}
\end{comment}
For $f\in\mathscr H$, we define its spectral coefficients by
\[
 h_{\kappa,m}(E)
 :=(\mathcal P_\kappa f_{\kappa,m})(E)
 =
 \begin{pmatrix}
  h_{\kappa,m,+}(E)\\
  h_{\kappa,m,-}(E)
 \end{pmatrix},
 \qquad E>0.
\]
More explicitly, for radial data,
\[
 h_{\kappa,m,\epsilon}(E)
 =
 \int_0^\infty
 \Psi_{\kappa,\epsilon}(Er)^*
 f_{\kappa,m}(r)\,r^2\dd r.
\]
For general $L^2$ data, these coefficients are defined by
the unitary extension of $\mathcal P_\kappa$.
The sign $\epsilon$ labels the energy branch;
the superscripts $\pm$ on $\Phi_{\kappa,m}^{\pm}$
label the two angular basis vectors in a fixed channel. Then we have the following key representation formulas: 
\begin{align} 
 (e^{-it\mathcal{D}_\nu}f)_{\kappa, m}(r)
   &=\sum_{\epsilon=\pm1}\int_0^\infty
       e^{-it\epsilon E}\Psi_{\kappa,\epsilon}(Er)
       h_{\kappa,m,\epsilon}(E)E^2\dd E,
       \label{eq:flow-representation}\\
 \norm{|\Dnu|^sf}_{L^2}^2
   &=\sum_{\kappa,m,\epsilon}\int_0^\infty
       |h_{\kappa,m,\epsilon}(E)|^2E^{2s+2}\dd E,
       \qquad s\ge0.
       \label{eq:spectral-sobolev-coefficients}
\end{align}

\subsection{Generalized eigenfunction estimates}\label{subsec:eigenfunctions}

We record here the estimates on $\Psi_{\kappa,\epsilon}$ in \eqref{eq:normalized-energy-branches} that
enter the subsequent proofs. The following pointwise bound, that holds for $|\kappa|\geq 4$, $\epsilon=\pm1$ and $j=0,1$, has been proved in 
\cite[Theorem~1.1 and Remark~1.1]{CSZ}: 
\begin{equation}\label{eq:uniform-eigenfunctions}
 |\partial_\rho^j\Psi_{\kappa,\epsilon}(\rho)|
 \le C
 \begin{cases}
  \bigl(\min\{\rho/2,1\}\bigr)^{\gamma_\kappa-1-j}e^{-d|\kappa|},
       &0<\rho\le |\kappa|/2,\\[2pt]
|\kappa|^{-3/4}(|\rho-|\kappa||+|\kappa|^{1/3})^{-1/4},
       &|\kappa|/2\le\rho\le2|\kappa|,\\[2pt]
  \rho^{-1},&\rho\ge2|\kappa|
 \end{cases}
\end{equation}
for some constants $C,d>0$, independent of $\kappa,\epsilon,\rho$.

For each fixed $\kappa\ne0$, the same estimates
\cite[Eq.~(1.6) and Eq.~(1.8)]{CSZ}, with a
$\kappa$-dependent constant, yield
\begin{equation}\label{eq:fixed-eigenfunctions}
 |\partial_\rho^j\Psi_{\kappa,\epsilon}(\rho)|
 \le C_{\kappa,\nu}
 \begin{cases}
  \rho^{\gamma_\kappa-1-j},&0<\rho\le1,\\
  \rho^{-1},&\rho\ge1,
 \end{cases}
 \qquad j=0,1,\quad\epsilon=\pm1.
\end{equation}

Finally, we record the following asymptotic behaviour in zero:
\begin{equation}\label{eq:frobenius}
 \Psi_{\kappa,\epsilon}(\rho)
   =\rho^{\gamma_\kappa-1}
      \bigl(v_{\kappa,\epsilon}
                 +O_{\kappa,\nu}(\rho)\bigr),
 \qquad v_{\kappa,\epsilon}\ne0,
 \qquad \rho\downarrow0.
\end{equation}
Indeed, the explicit formula
\eqref{eq:normalized-coulomb-W}
(cf.\ \cite[Eq.~(2.7)]{CSZ}), together with
${}_1F_1(a,b,z)=1+O(z)$ as $z\to0$
\cite[Eq.~(13.2.13)]{DLMF}, gives the desired expansion.

\section{Weighted estimates at fixed spectral frequency}
\label{sec:weighted-input}

\begingroup
The high-angular argument uses three estimates on a fixed Coulomb
energy interval: local energy, rapid smallness below the turning
radius, and regularity of the singular potential term on a compact
region. We derive them from the spectral representation
\eqref{eq:flow-representation} and the eigenfunction bounds
of Subsection~\ref{subsec:eigenfunctions}. Their Fourier-localized
versions will supply the transition weight in
\eqref{eq:s3-transition-weight}.
\par
\endgroup

We first observe that Coulomb spectral localization implies
temporal Fourier localization of the flow. Indeed, by
\eqref{eq:flow-representation} and the identity
\[
 \mathcal F_t(e^{-it\epsilon E})(\tau)
 =\delta(\tau+\epsilon E),
\]
for $0<a<b<\infty$ we have
\begin{equation}\label{eq:temporal-support}
 g=\ind_{[a,b]}(|\Dnu|)g
 \quad\Longrightarrow\quad
 \supp\mathcal F_t(e^{-it\Dnu}g)
 \subset\{\tau:a\le|\tau|\le b\}.
\end{equation}
This temporal localization is preserved under time-independent
spatial operators whenever the corresponding expressions
are well defined.

Let
\[
 B_r=\{x\in\R^3: |x|<r\},\quad A_R=\{x\in\R^3: R\le|x|<2R\},\quad
 R\in\mathcal R=\{2^j:j=0,1,\ldots\}.
\]
Define the local-energy and forcing norms
\begin{align}
 \norm v_X&=\norm v_{L^2_tL^2_x(B_1)}
       +\sup_{R\in\mathcal R}R^{-1/2}\norm v_{L^2_tL^2_x(A_R)},
       \label{eq:s3-X}\\
 \norm F_Y&=\norm F_{L^2_tL^2_x(B_1)}
       +\sum_{R\in\mathcal R}R^{1/2}\norm F_{L^2_tL^2_x(A_R)}.
       \label{eq:s3-Y}
\end{align}

The following bounds are uniform in the angular scale.

\begin{proposition}
\label{prop:s3-main-input}
Fix $|\nu|<1$ and $0<a<b<\infty$. Let $u=e^{-it\Dnu}g$ with 
\begin{equation}\label{eq:s3-data}
 g=\ind_{[a,b]}(|\Dnu|)g,\qquad
 g=\ind_{[L/2,2L]}(|K|)g,\qquad\qquad M=\norm g_2.
\end{equation}
Fix $c>0$ with $c\le\min\{1,(16b)^{-1}\}$. Then there is $L_0\ge\max\{8,4b,2/c\}$ such that for $L\ge L_0$,
\begin{align}
 \norm u_X+\norm u_{L^\infty_tL^2_x}&\le CM,
 \label{eq:s3-main-energy}\\
 \norm u_{L^2_tL^2_x(|x|<2cL)}&\le C_NL^{-N}M
       \qquad\text{for every }N\ge0.
 \label{eq:s5-input-interior}
\end{align}
For each fixed compactly supported smooth radial cutoff $\eta$,
there is $L_\eta\ge L_0$ such that, for $L\ge L_\eta$,
\begin{equation}\label{eq:s5-input-core}
 \norm{\eta u/|x|}_{L^2_tH^1_x}\le C_\eta M.
\end{equation}
All the constants are independent of the angular scale $L$.
\end{proposition}

Ordinary Fourier localization preserves these bounds and yields the weighted angular estimate needed in Lemma~\ref{lem:s5-angular-transition}.
\begin{corollary}
\label{lem:s3-filtered-interior}
Under the hypotheses of Proposition~\ref{prop:s3-main-input}, let $u=e^{-it\Dnu}g$. Fix $c>0$ with $c\le\min\{1,(16b)^{-1}\}$ and
$\psi\in C_c^\infty((0,\infty))$, and set
\[
 T_\sigma=\psi(|D|)\Pi_\sigma(D),\qquad
 z_\sigma=T_\sigma u,\qquad \sigma=\pm1
\]
where $\Pi_\sigma(\xi)=\frac12\left(I_4+
             \sigma\frac{\alpha\cdot\xi}{|\xi|}\right)$.
For $L\ge L_0$,
\begin{align}
 \norm{z_\sigma}_X+\norm{z_\sigma}_{L^\infty_tL^2_x}
     &\le CM, \label{eq:s3-filtered-X}\\
 \norm{z_\sigma}_{L^2_tL^2_x(|x|<cL)}
     &\le C_NL^{-N}M
       \qquad(N\ge0). \label{eq:s3-filtered-interior}
\end{align}
Moreover, $z_\sigma$ remains in the angular block
\eqref{eq:s3-data}, and on every radial measurable set $A$,
\begin{equation}\label{eq:s3-filtered-angular}
 \norm{(-\Delta_{\mathbb S^2})z_\sigma}_{L^2_tL^2_x(A)}
 \le CL^2\norm{z_\sigma}_{L^2_tL^2_x(A)}.
\end{equation}
Consequently,
\begin{equation}\label{eq:s3-transition-weight}
\norm{\langle x\rangle^{-3}(-\Delta_{\mathbb S^2})z_\sigma}_Y
 \le CM.
\end{equation} 
All the constants are independent of $L$.
\end{corollary}

\begin{remark}
\begingroup
The $X$ estimate is also contained in
\cite[Theorem~3]{Danesi}. Here we use
\cite[Proposition~4.1]{CSZ} and time Plancherel to make its
uniformity explicit. Both interior smallness and the core
bound follow directly from the first region of
\eqref{eq:uniform-eigenfunctions}; the core argument below
therefore requires no additional channel-dependent smoothing
constant.
\par
\endgroup
\end{remark}

\subsection{Proof of Proposition~\ref{prop:s3-main-input}}

Recall \eqref{eq:flow-representation} and
\eqref{eq:spectral-sobolev-coefficients}. Write
$n=|\kappa|$, $\gamma_\kappa=\sqrt{\kappa^2-\nu^2}$,
and let $h_{\kappa,m,\epsilon}$ be the coefficients supplied by Proposition~\ref{thm:spectral-input}. Then
\begin{align}
 u_{\kappa,m}(t,r)&=\sum_{\epsilon=\pm1}\int_a^b
      e^{-it\epsilon E}\Psi_{\kappa,\epsilon}(Er)
      h_{\kappa,m,\epsilon}(E)E^2\dd E,
      \label{eq:s3-spectral}\\
 M^2&=\sum_{\kappa,m,\epsilon}\int_a^b
      |h_{\kappa,m,\epsilon}(E)|^2E^2\dd E.
      \label{eq:s3-spectral-M}
\end{align}
Notice that, in our assumption \eqref{eq:s3-data} on the initial datum, only channels with $L/2\le n\le2L$ occur. Plancherel in time gives
\begin{equation}\label{eq:s3-Plancherel}
 \int_\R|u_{\kappa,m}(t,r)|^2\dd t
 =2\pi\sum_{\epsilon=\pm1}\int_a^b
     |\Psi_{\kappa,\epsilon}(Er)|^2
     |h_{\kappa,m,\epsilon}(E)|^2E^4\dd E.
\end{equation}
The identity \eqref{eq:s3-Plancherel} holds in every fixed
partial-wave channel; we will combine it with the radial shell bound
below to prove \eqref{eq:s3-main-energy}, and with the small-radius
eigenfunction bound to prove \eqref{eq:s5-input-interior}.
Angular orthogonality permits summation in $(\kappa,m)$ without
a factor for the number of channels.

We start with the following integral estimate on the generalized eigenfunctions.
\begin{lemma}[Uniform radial shell integral]\label{lem:s3-shell}
For $L\ge L_0$, $|\kappa|=n\in[L/2,2L]$, $E\in[a,b]$, every $R\ge1$, and $\epsilon=\pm1$,
\begin{align}
 \int_0^1|\Psi_{\kappa,\epsilon}(Er)|^2 \,r^2\dd r&\le C,
 \label{eq:s3-core-integral}\\
 \int_R^{2R}|\Psi_{\kappa,\epsilon}(Er)|^2 \,r^2\dd r&\le CR.
 \label{eq:s3-shell-integral}
\end{align}
\end{lemma}

\begin{proof}
By \cite[Proposition~4.1, (4.1)]{CSZ} and the fixed normalization
of Section~\ref{sec:preliminaries}, uniformly in $\kappa$,
\[
 \int_S^{2S}|\Psi_{\kappa,\epsilon}(s)|^2s^2\dd s
 \lesssim
 \begin{cases}
 S^{2\gamma_\kappa+1},&0<S\le1,\\
 S,&S\ge1.
 \end{cases}
\]
Changing variables $s=Er$ gives
\[
 \int_R^{2R}|\Psi_{\kappa,\epsilon}(Er)|^2r^2\dd r
 \lesssim E^{-2}R\lesssim_a R \qquad(R>0).
\]
This proves \eqref{eq:s3-shell-integral}. Summing over
$R=2^{-j}$, $j\ge1$, proves \eqref{eq:s3-core-integral}.
\end{proof}

\begin{proof}[Proof of Proposition~\ref{prop:s3-main-input}]
We prove the three bounds in turn.

\smallskip\noindent\emph{The $X$ and energy bounds - estimate \eqref{eq:s3-main-energy}.}
Integrate \eqref{eq:s3-Plancherel} against $r^2\dd r$ on $A_R$
and sum over the angular basis. Lemma~\ref{lem:s3-shell} and
$E^4\le b^2E^2$ give
$\norm u_{L^2_tL^2_x(A_R)}^2\le CRM^2$; on $B_1$ the bound is
$CM^2$. Taking the weighted supremum gives $\norm u_X\le CM$.
Unitarity of $e^{-it\Dnu}$ gives
$\norm u_{L^\infty_tL^2_x}=M$. This proves \eqref{eq:s3-main-energy}.

\smallskip\noindent\emph{Rapid interior smallness - estimate \eqref{eq:s5-input-interior}.}
We use the small-radius part of the uniform eigenfunction estimate
\eqref{eq:uniform-eigenfunctions}. For $n\ge4$, $0<\rho\le n/2$, and either energy sign,
the bound reads
\begin{equation}\label{eq:s3-eigen-bound}
 |\Psi_{\kappa,\epsilon}(\rho)|
 \le C\bigl(\min\{\rho/2,1\}\bigr)^{\gamma_\kappa-1}e^{-dn}
 \le Ce^{-dn},
 \qquad \gamma_\kappa>1,
\end{equation}
where $C,d>0$ are independent of $n$.

If $r<2cL$ and $E\le b$, then
$Er\le2bcL\le L/8\le n/4$. Consequently
\[
 \int_0^{2cL}|\Psi_{\kappa,\epsilon}(Er)|^2r^2\dd r
 \le CL^3e^{-2dn}\le CL^3e^{-dL}.
\]
Insert this in \eqref{eq:s3-Plancherel} and use
\eqref{eq:s3-spectral-M}. The squared left-hand side of
\eqref{eq:s5-input-interior} is at most $CL^3e^{-dL}M^2$,
which is bounded by $C_N^2L^{-2N}M^2$ for every $N$.

\smallskip\noindent\emph{Compact-region regularity:
estimate \eqref{eq:s5-input-core}.}
Choose $R_\eta\ge1$ with $\supp\eta\subset B_{R_\eta}$,
and increase $L_\eta$ so that $bR_\eta\le L/4$.
Then $Er\le n/2$ for $E\in[a,b]$ and $r<R_\eta$.
Put $r_*=\min\{1,2/b\}$. The first line of
\eqref{eq:uniform-eigenfunctions}, with $j=0$, gives
\[
 \begin{aligned}
 \int_0^{R_\eta}|\Psi_{\kappa,\epsilon}(Er)|^2r^{-2}\,\dd r
 &\le C e^{-2dn}
 \left[
   (b/2)^{2\gamma_\kappa-2}
       \int_0^{r_*}r^{2\gamma_\kappa-4}\,\dd r
       +\int_{r_*}^{R_\eta}r^{-2}\,\dd r
 \right]\\
 &\le C_\eta e^{-2dn}.
 \end{aligned}
\]
Indeed, $\gamma_\kappa\ge\sqrt{15}>3/2$ and
$br_*/2\le1$, so the first weighted integral contributes at most
$r_*^{-1}/(2\gamma_\kappa-3)$. Combining this estimate
with \eqref{eq:s3-Plancherel} and angular orthogonality yields
\begin{equation}\label{eq:s3-core-weight}
 \norm{u/|x|^2}_{L^2_tL^2_x(B_{R_\eta})}\le C_\eta M.
\end{equation}
Set $r=|x|$ and $w=\eta u/r$. Away from $x=0$,
the equation for $u$ gives
\[
 (i\partial_t-\Dzero)w
   =-\nu\frac{\eta u}{r^2}
       +i\alpha\cdot\nabla(\eta/r)u.
\]
By compact support and \eqref{eq:s3-core-weight},
\[
 \norm w_{L^2_tL^2_x}
 +\norm{\eta u/r^2}_{L^2_tL^2_x}
 +\norm{\nabla(\eta/r)u}_{L^2_tL^2_x}
 \lesssim_\eta M.
\]
The time-independent multiplier $\eta/r$ preserves the
temporal support $|\tau|\le b$, so
$\norm{\partial_t w}_{L^2_tL^2_x}\le b\norm w_{L^2_tL^2_x}$.
Thus, away from the origin,
\[
 \Dzero w=i\partial_t w+\nu\frac{\eta u}{r^2}
                -i\alpha\cdot\nabla(\eta/r)u=:G,
 \qquad \norm G_{L^2_tL^2_x}\lesssim_\eta M.
\]
This identity extends across the origin. To see this, choose
a smooth radial $\chi_\varepsilon$ vanishing on $B_\varepsilon$
and equal to one outside $B_{2\varepsilon}$, with
$|\nabla\chi_\varepsilon|\lesssim\varepsilon^{-1}$.
Then
\[
 \norm{[\Dzero,\chi_\varepsilon]w}_{L^2_tL^2_x}
 \lesssim_\eta
 \norm{u/r^2}_{L^2_tL^2_x(\varepsilon<r<2\varepsilon)}
 \longrightarrow0.
\]
Passing to the limit in
$\Dzero(\chi_\varepsilon w)
 =\chi_\varepsilon G+[\Dzero,\chi_\varepsilon]w$
gives $\Dzero w=G$ on all of $\R^3$.
Finally, $\Dzero^2=-\Delta I_4$ and Plancherel yield
\[
 \norm w_{L^2_tH^1_x}
 \lesssim\norm w_{L^2_tL^2_x}+\norm{\Dzero w}_{L^2_tL^2_x}
 \lesssim_\eta M.
\]
\end{proof}

\subsection{Proof of Corollary~\ref{lem:s3-filtered-interior}}

Before proving the Corollary, let us give two useful preliminary results.

\begin{lemma}\label{lem:s3-weights}
If $\alpha>1/2$ and $\beta>1$, then
\begin{equation}\label{eq:s3-weights}
 \norm{\langle x\rangle^{-\alpha}v}_{L^2_tL^2_x}\le C_\alpha\norm v_X,
 \qquad \norm{\langle x\rangle^{-\beta}v}_Y\le C_\beta\norm v_X.
\end{equation}
Furthermore,
\begin{equation}\label{eq:s3-pairing}
 \left|\int_{\R\times\R^3}v^*F\dd x\dd t\right|
 \le\norm v_X\norm F_Y,
\end{equation}
and for $H\ge1$,
\begin{equation}\label{eq:s3-balls}
 \norm v_{L^2_tL^2_x(|x|<H)}
 \le C H^{1/2}\norm v_X.
\end{equation}
\end{lemma}

\begin{proof}
The claims follow by applying Cauchy--Schwarz on each shell and
summing the dyadic geometric series
$\sum_RR^{1-2\alpha}$ and $\sum_RR^{1-\beta}$.
For \eqref{eq:s3-balls}, sum the squares of the $X$ shell
bounds for $R\lesssim H$; their sum is at most $CH\norm v_X^2$.
\end{proof}

\begin{lemma}
\label{lem:s3-free-sign-XY}
Let $\psi\in C_c^\infty((0,\infty))$ and
$T_\sigma=\psi(|D|)\Pi_\sigma(D)$, $\sigma=\pm1$.
Then
\[
 \norm{T_\sigma v}_X\le C_\psi\norm v_X,
 \qquad
 \norm{T_\sigma F}_Y\le C_\psi\norm F_Y.
\]
Moreover, if $k_\sigma$ is the spatial convolution kernel
of $T_\sigma$, then for every $N\ge0$ and $H\ge1$,
\begin{equation}\label{eq:s3-free-sign-tail}
 \norm{\ind_{\{|x|\ge H\}}k_\sigma}_{L^1_x}
 \le C_{N,\psi}H^{-N}.
\end{equation}
The constants are independent of $\sigma$ and $L$.
\end{lemma}

\begin{proof}
The symbol
$m_\sigma(\xi)=\psi(|\xi|)\Pi_\sigma(\xi)$ belongs to
$C_c^\infty(\mathbb R^3;\mathbb C^{4\times4})$, because
$\psi$ vanishes near $\xi=0$. Integration by parts in
its inverse Fourier transform gives
$\norm{k_\sigma(x)}_{\mathrm{op}}
 \le C_{N,\psi}\langle x\rangle^{-N}$ for every $N$.
This proves \eqref{eq:s3-free-sign-tail} and shows that
\[
 \int_{\mathbb R^3}\norm{k_\sigma(y)}_{\mathrm{op}}
                         \langle y\rangle^{1/2}\,dy<\infty.
\]

Write $\tau_y f(t,x)=f(t,x-y)$. By
\eqref{eq:s3-balls}, translating $A_*$ or $A_R$
by $-y$ gives
\[
 \norm{\tau_y v}_X
 \lesssim\langle y\rangle^{1/2}\norm v_X.
\]
The analogous bound for $Y$ follows directly from its
shell definition. Indeed, if $F_S=\ind_{A_S}F$, then
$\tau_yF_S$ is supported in $B_{2S+|y|}$, and
Cauchy--Schwarz over the dyadic output shells gives
\[
 \norm{\tau_yF_S}_Y
 \lesssim (S+|y|)^{1/2}\norm{F_S}_{L^2_tL^2_x}
 \lesssim \langle y\rangle^{1/2}
                 S^{1/2}\norm{F_S}_{L^2_tL^2_x}.
\]
The same estimate holds for $F_*=\ind_{A_*}F$ with
$S=1$. Summing the input shells yields
$\norm{\tau_yF}_Y
 \lesssim\langle y\rangle^{1/2}\norm F_Y$.

Finally, $T_\sigma f=\int k_\sigma(y)\tau_y f\,dy$.
Minkowski's inequality and the finite kernel moment
give both asserted operator bounds.
\end{proof}

\begin{proof}[Proof of Corollary~\ref{lem:s3-filtered-interior}]
\smallskip\noindent
\emph{The $X$ and energy bounds -- estimate
\eqref{eq:s3-filtered-X}.}
By Lemma~\ref{lem:s3-free-sign-XY} and
\eqref{eq:s3-main-energy},
$\norm{z_\sigma}_X\lesssim\norm u_X\lesssim M$.
The $L^2_x$ multiplier bound for $T_\sigma$ gives
$\norm{z_\sigma}_{L^\infty_tL^2_x}\lesssim M$.
Let $k_\sigma$ denote the kernel from that lemma; its tail
estimate \eqref{eq:s3-free-sign-tail} will be used below.

\smallskip\noindent
\emph{Rapid interior smallness -- estimate
\eqref{eq:s3-filtered-interior}.}
Put 
$$H=cL\ge2.$$ Split $u$ into its parts on $B_{2H}$
and $B_{2H}^c$. By the $L^2_x$ multiplier bound and
\eqref{eq:s5-input-interior},
\[
 \norm{\ind_{B_H}T_\sigma(\ind_{B_{2H}}u)}_{L^2_tL^2_x}
 \le C\norm{u}_{L^2_tL^2_x(B_{2H})}
 \le C_NL^{-N}M.
\]
For the other part, set
$E_j=\{2^{j+1}H\le|y|<2^{j+2}H\}$, $j\ge0$.
If $x\in B_H$ and $y\in E_j$, then
$|x-y|\ge2^jH$. Young's inequality for convolution together with 
\eqref{eq:s3-free-sign-tail} and the $X$ bound
for $u$ give
\[
\begin{aligned}
 \norm{\ind_{B_H}T_\sigma(\ind_{B_{2H}^c}u)}_{L^2_tL^2_x}
 &\le \sum_{j\ge0}
   \norm{\ind_{\{|w|\ge2^jH\}}k_\sigma}_{L^1_w}
   \norm{u}_{L^2_tL^2_x(E_j)}\\
 &\lesssim_A M\sum_{j\ge0}(2^jH)^{1/2-A}
 \lesssim_A MH^{1/2-A}.
\end{aligned}
\]
%\jz{\eqref{eq:s3-free-sign-tail}? $|w|\ge 2^j H$ or $|x|\ge 2^j H$?}
Here $\norm{u}_{L^2_tL^2_x(E_j)}
\lesssim(2^jH)^{1/2}M$ follows directly from
$\norm u_X\lesssim M$. Taking $A$ arbitrarily large
proves \eqref{eq:s3-filtered-interior}.

\smallskip\noindent
\smallskip\noindent
\emph{Angular localization -- estimate
\eqref{eq:s3-filtered-angular}.}
Since $|\Dzero|=|D|$, we have
\[
 T_\sigma=\psi(|\Dzero|)
           \ind_{(0,\infty)}(\sigma\Dzero).
\]
Thus $T_\sigma$ is a spectral multiplier of $\Dzero$
and, by the partial-wave decomposition, preserves each
angular channel. In particular, $z_\sigma$ remains in
the $|K|$ block $[L/2,2L]$.
Since the orbital degrees in each channel are
$|\kappa|-1$ and $|\kappa|$, the corresponding eigenvalues
of $-\Delta_{\mathbb S^2}$ are bounded by $CL^2$.
Angular orthogonality at each radius, followed by
integration in radius and time, yields
\eqref{eq:s3-filtered-angular}.

\smallskip\noindent
\emph{The transition weight -- estimate
\eqref{eq:s3-transition-weight}.}
On $B_1$ and the shells $A_R$ with $R<H/2$, the
interior estimate applies. Since
$\sum_{R\in\mathcal R}R^{1/2}(1+R)^{-3}<\infty$,
their contribution to
$L^2\norm{\langle x\rangle^{-3}z_\sigma}_Y$
is at most $C_NL^{2-N}M$. On the remaining shells,
\eqref{eq:s3-filtered-X} gives
\[
\begin{aligned}
 L^2\sum_{R\ge H/2}R^{1/2}
   \norm{\langle x\rangle^{-3}z_\sigma}_{L^2_tL^2_x(A_R)}
 &\lesssim L^2M\sum_{R\ge H/2}R^{-2}
 \lesssim M,
\end{aligned}
\]
because $H=cL$. If we choose $N>2$ we obtain
$$
 L^2\norm{\langle x\rangle^{-3}z_\sigma}_Y
 \lesssim M.
$$
 Finally,
since $[\Delta_{\mathbb{S}^2},\langle x \rangle]=0$, we get
\[
 \norm{\langle x\rangle^{-3}(-\Delta_{\mathbb S^2})z_\sigma}_Y
 \lesssim L^2\norm{\langle x\rangle^{-3}z_\sigma}_Y
 \lesssim M,
\]
which completes the proof of \eqref{eq:s3-transition-weight}.
\end{proof}

\section{Uniform high-angular Strichartz estimates}
\label{sec:high-angular-gauge}

The purpose of this section is to prove the following

\begin{theorem}
\label{prop:s5-high-all}
Let $|\nu|<1$ and $0<a<b<\infty$. There is $L_0\ge1$ such that,
for every $L\ge L_0$ and $g\in L^2(\R^3;\C^4)$ satisfying
\begin{equation}\label{eq:s5-data}
 g=\ind_{[a,b]}(|\Dnu|)g,
 \qquad g=\ind_{[L/2,2L]}(|K|)g,
\end{equation}
one has, for every $2<p,q<\infty$ with $1/p+1/q\le1/2$,
\begin{equation}\label{eq:s5-main-mixed}
 \norm{e^{-it\Dnu}g}_{L^p(\R_t;L^q(\R^3_x))}
 \le C_{\nu,a,b,p,q}\norm g_{L^2},
\end{equation}
with a constant independent of $L$.
\end{theorem}

We briefly describe the strategy of the proof, starting
with a decomposition of the solution into characteristic
and off-characteristic components. Put
\[
 u(t)=e^{-it\Dnu}g,\qquad M=\norm g_{L^2},\qquad
 V(x)=-\nu/|x|.
\]
We increase $L_0$ when necessary so that the estimates of
Proposition~\ref{prop:s3-main-input} apply to every fixed
compact cutoff used below.

Choose $\psi\in C_c^\infty((0,\infty))$ equal to one near
$[a/2,2b]$ and set
\begin{equation}\label{eq:s5-free-signs}
 z_\sigma=T_\sigma u,\qquad
 T_\sigma=\psi(|D|)\Pi_\sigma(D),\qquad
 \Pi_\sigma(\xi)=\frac12\left(I_4+
                \sigma\frac{\alpha\cdot\xi}{|\xi|}\right),
 \quad \sigma=\pm1.
\end{equation}
With $u_{\mathrm{off}}=(1-\psi(|D|))u$, we have
\begin{equation}\label{eq:s5-final-decomposition}
 u=u_{\mathrm{off}}+z_++z_-.
\end{equation}
Here $\Pi_++\Pi_-=I_4$ away from zero, and
$T_\sigma\Dzero=\sigma|D|T_\sigma$.

The symbol of $i\partial_t-\Dzero$ is
$-\tau I_4-\alpha\cdot\xi$, and the free characteristic
surfaces are $\tau=\pm|\xi|$.
By \eqref{eq:temporal-support}, the temporal frequencies
of $u$ satisfy $a\le|\tau|\le b$, while on the spatial
Fourier support of $u_{\mathrm{off}}$ either $|\xi|<a/2$
or $|\xi|>2b$. Thus the space--time Fourier support of
$u_{\mathrm{off}}$ is separated from the characteristic
surfaces, allowing us to control this component by
an elliptic argument.

The main part of the proof concerns the components
$z_\sigma$. We first derive their half-wave equations
and establish the required inhomogeneous free half-wave
estimate. We then introduce the conic gauges, control
the resulting error terms uniformly in $L$, and reconstruct
the components $z_\sigma$ from the gauged fields.

\begin{comment}
Throughout, $X$ and $Y$ are exactly the space--time shell
spaces in \eqref{eq:s3-X}--\eqref{eq:s3-Y}. For reference,
Proposition~\ref{prop:s3-main-input} supplies
\par
\endgroup
\begin{align}
 \norm u_X+\norm u_{L^\infty_tL^2_x}&\le CM,
 \label{eq:s3-main-energy}\\
 \norm u_{L^2_tL^2_x(|x|<2cL)}&\le C_NL^{-N}M
 \qquad(N\ge0),\label{eq:s5-input-interior}\\
 \norm{\eta u/|x|}_{L^2_tH^1_x}&\le C_\eta M
 \label{eq:s5-input-core}
\end{align}
for some fixed $c>0$ and every fixed compactly supported smooth
radial cutoff $\eta$. Increase $L_0$ to cover these estimates and
the finitely many cutoffs used below; assume also $cL_0/2\ge1$.
All time norms are over $\R$. We first work with the spectral
test class of Definition~\ref{def:test-class} and pass to general data at the end of
the section.
\end{comment}

\subsection{The off-characteristic component}
\label{subsec:s5-off}

Since $1-\psi(|D|)$ commutes with $\Dzero$, we have the
following Dirac equation
\begin{equation}\label{eq:s5-off-equation}
 (i\partial_t-\Dzero)u_{\mathrm{off}}
       =(1-\psi(|D|))Vu.
\end{equation}
To estimate $u_{\mathrm{off}}$, we first establish an
$L^2_tH^1_x$ bound for the forcing term $Vu$.
An elliptic estimate away from the free characteristic
set then gives one additional spatial derivative.

The result of this subsection is thus the following:
\begin{proposition}
\label{lem:s5-off-characteristic}
The off-characteristic component $u_{\mathrm{off}}$ solving \eqref{eq:s5-off-equation} satisfies
\begin{equation}\label{eq:s5-off-H2}
 \norm{u_{\mathrm{off}}}_{L^2_tH^2_x}\le CM.
\end{equation}
Consequently,
\begin{equation}\label{eq:s5-off-mixed}
 \norm{u_{\mathrm{off}}}_{L^p_tL^q_x}
 \le C_{p,q}M,\qquad 2\le p,q\le\infty.
\end{equation}
\end{proposition}

\begin{proof}

Put $v=\langle x\rangle^{-1}u$. The $X$ estimate
\eqref{eq:s3-main-energy} together with Lemma~\ref{lem:s3-weights} imply
$\norm v_{L^2_tL^2_x}\lesssim M$ and also 
$\norm{\partial_tv}_{L^2_tL^2_x}\lesssim M$. 

The function $v$ then solves the following equation:
\begin{equation}\label{eq:s5-weighted-free-equation}
 (i\partial_t-\Dzero)v
   =\bigl(V-i\alpha\cdot\frac x {\langle x\rangle^{2}}\bigr)v.
\end{equation}
The second coefficient is bounded. Near the origin,
$Vv\in L^2_tL^2_x$ by \eqref{eq:s5-input-core}; away from the
origin, $V$ is bounded and $v\in L^2_tL^2_x$. Thus
$\Dzero v\in L^2_tL^2_x$ and thus
\begin{equation}\label{eq:s5-weighted-H1}
 \norm v_{L^2_tH^1_x}\lesssim M.
\end{equation}
Choose a fixed smooth radial $\eta$ equal to one near the origin and split
\[
 Vu=\eta Vu+(1-\eta)Vu=\eta Vu+(1-\eta)(\langle x\rangle V)v.
\]
The first term is $-\nu\eta u/|x|$ and belongs to
$L^2_tH^1_x$ by \eqref{eq:s5-input-core}. The multiplier
$(1-\eta)\langle x\rangle V$ belongs to $W^{1,\infty}(\R^3)$ (since it is smooth, bounded and supported away from $0$), so thanks to 
\eqref{eq:s5-weighted-H1} we have proved the following
\begin{equation}\label{eq:s5-free-source}
 (i\partial_t-\Dzero)u=Vu,
 \qquad \norm{Vu} _{L^2_tH^1_x}\lesssim M.
\end{equation}
The temporal Fourier supports of $Vu$ lies in
$a\le|\tau|\le b$. On the support of $1-\psi(|\xi|)$,
either $|\xi|<a/2$ or $|\xi|>2b$. Thus these frequencies
are separated from both free characteristic surfaces
$|\tau|=|\xi|$. More precisely,
\[
 \norm{(-\tau I_4-\alpha\cdot\xi)^{-1}}_{op}=
 \max\{\frac{1}{\bigl|\tau-|\xi|\bigr|},\frac{1}{\bigl|\tau+|\xi|\bigr|}\}
 =\frac{1}{\bigl||\tau|-|\xi|\bigr|}
 \lesssim_{a,b}\langle\xi\rangle^{-1}
\]
on the relevant support. Fourier transformation of
$(i\partial_t-\Dzero)u=Vu$ therefore gives, there,
\[
 \widehat{u_{\mathrm{off}}}(\tau,\xi)
 =(1-\psi(|\xi|))
   (-\tau I_4-\alpha\cdot\xi)^{-1}
   \widehat{Vu}(\tau,\xi).
\]
Both sides vanish outside the temporal band and thus Plancherel yields
\[
 \norm{u_{\mathrm{off}}}_{L^2_tH^2_x}
 \lesssim \norm{Vu}_{L^2_tH^1_x}
 \lesssim M.
\]

\begin{comment}
\begingroup
Choose $\theta\in C_c^\infty(\R\setminus\{0\})$ equal to one
near $\{\tau:a\le|\tau|\le b\}$ and supported where
$3a/4<|\tau|<3b/2$. With the convention
\eqref{eq:fourier-conventions}, Fourier transformation of
\eqref{eq:s5-free-source} gives
\[
 (-\tau I_4-\alpha\cdot\xi)\widehat u(\tau,\xi)
       =\widehat{Vu}(\tau,\xi).
\]
This matrix is invertible on the support of
$\theta(\tau)(1-\psi(|\xi|))$. Indeed, there either
$|\xi|<a/2$ or $|\xi|>2b$, while
$3a/4<|\tau|<3b/2$. Define
\begin{equation}\label{eq:s5-elliptic-multiplier}
 m(\tau,\xi)=\theta(\tau)(1-\psi(|\xi|))
                 (-\tau I_4-\alpha\cdot\xi)^{-1},
\end{equation}
extended by zero across the characteristic set, where the
cutoff vanishes on a neighborhood. The inverse is bounded
at small $|\xi|$ and is $O(|\xi|^{-1})$ at infinity, so
\[
 \sup_{\tau,\xi}\langle\xi\rangle
                       \norm{m(\tau,\xi)}<\infty.
\]
Multiplying the distributional Fourier identity by $m$
and using $\theta(D_t)u=u$ yields
$u_{\mathrm{off}}=m(D_t,D_x)H$. Thus no homogeneous
characteristic contribution remains in this component.
Plancherel and \eqref{eq:s5-free-source} now give
\[
 \norm{u_{\mathrm{off}}}_{L^2_tH^2_x}
       \lesssim\norm{Vu}_{L^2_tH^1_x}\lesssim M,
\]
which proves \eqref{eq:s5-off-H2}.
\par
\endgroup
\end{comment}
Finally, $u_{\mathrm{off}}$ retains the compact temporal
Fourier support of $u$. Temporal Bernstein and
$H^2_x(\R^3)\hookrightarrow L^q_x(\R^3)$ for $2\le q\le\infty$
give \eqref{eq:s5-off-mixed}.
\end{proof}

\subsection{The characteristic sign components}\label{subsec:s5-characteristic}

The components $z_\sigma$ defined in \eqref{eq:s5-free-signs}
have spatial Fourier support in a fixed annulus, but their
space--time Fourier support may meet the characteristic
surface $\tau=-\sigma|\xi|$.
Thus the elliptic argument of Subsection~\ref{subsec:s5-off} does not apply.
The difficulty is the $|x|^{-1}$ tail of $V$: the $X$ bound
alone does not put $Vu$ in the forcing space $Y$.
We first separate this tail and then derive equations for its sign components.

Set
\[
 V_s(x)=-\frac{\nu}{\langle x\rangle}.
\]
Then, the equation for $z_\sigma$ becomes
\[
 (i\partial_t-\sigma|D|)z_\sigma
       =T_\sigma(V_su)+T_\sigma(V-V_s)u.
\]
The potential does not commute with $T_\sigma$; rather,
\[
 T_\sigma(V_su)
   =V_s z_\sigma+[T_\sigma,V_s]u.
\]
Consequently,
\begin{equation}\label{eq:s5-z-equation}
 (i\partial_t-\sigma|D|-V_s)z_\sigma=F_\sigma,
 \qquad F_\sigma=T_\sigma(V-V_s)u+[T_\sigma,V_s]u.
\end{equation}

Now, notice that the term $(V-V_s)=O(|x|^{-3})$ at infinity, and retains the Coulomb singularity in the origin. on the other hand, 
the potential $V_s$ is regular in the origin and retains the $|x|^{-1}$ decay as $V$ at infinity. The free half-wave estimate proved in the next subsection
uses the $Y$ norm of the forcing. We first verify that the
short-range and commutator terms collected in $F_\sigma$
belong to $Y$. The remaining term $V_sz_\sigma$ will be
treated by the conic gauges.

\begin{lemma}
\label{lem:s5-characteristic}
For $\sigma=\pm1$, the source term $F_\sigma$ in \eqref{eq:s5-z-equation}
satisfies
\[
 \norm{F_\sigma}_Y\le CM.
\]
\end{lemma}

\begin{proof}
Let us start by estimating the term $T_\sigma(V-V_s)u$.
Choose a smooth radial cutoff $\eta$ equal to one on $B_1=\{x:|x|<1\}$ and supported in $B_2$ (we recall that $B_r=\{x:|x|<r\}$).
On $B_1$, \eqref{eq:s5-input-core} yields
\[
 \norm{(V-V_s)u}_{L^2_tL^2_x(B_1)}
 \lesssim\norm{\eta u/|x|}_{L^2_tL^2_x}\lesssim M.
\]
For $r=|x|\ge1$,
\[
 |V-V_s|=\frac{|\nu|}{r\langle r\rangle(\langle r\rangle+r)}\lesssim r^{-3}.
\]
On each dyadic outer shell, \eqref{eq:s3-main-energy} therefore gives
\[
 R^{1/2}\norm{(V-V_s)u}_{L^2_tL^2_x(A_R)}
 \lesssim R^{1/2}R^{-3}R^{1/2}M=R^{-2}M.
\]
Summing in $R$ proves $\norm{(V-V_s)u}_Y\lesssim M$. The
$Y$ boundedness of $T_\sigma$ gives
$\norm{T_\sigma((V-V_s)u)}_Y\lesssim M$.

We now estimate the term $[T_\sigma,V_s]u$. Let $k_\sigma$ be the rapidly decreasing kernel of
$T_\sigma$. The commutator has kernel
$k_\sigma(x-y)(V_s(y)-V_s(x))$. We now have
\[
\begin{aligned}
 |V_s(y)-V_s(x)|
 &=|\nu|\frac{|\langle x\rangle-\langle y\rangle|}
                {\langle x\rangle\langle y\rangle}\\
 &\le |\nu|\frac{|x-y|}
                {\langle x\rangle\langle y\rangle}\\
 &\lesssim \langle y\rangle^{-2}
             |x-y|\langle x-y\rangle.
\end{aligned}
\]
The factor $|x-y|\langle x-y\rangle$ can be absorbed
into the rapidly decreasing kernel $k_\sigma(x-y)$.
Then,
Lemmas ~\ref{lem:s3-weights} and ~\ref{lem:s3-free-sign-XY} imply
\[
 \norm{[T_\sigma,V_s]u}_Y
 \lesssim\norm{\langle x\rangle^{-2}u}_Y
 \lesssim\norm u_X\lesssim M.
\]
The two terms in $F_\sigma$ are therefore bounded in $Y$ and the proof is complete.
\end{proof}

\subsection{The free half-wave estimate}
\label{subsec:s5-free}

Subsection~\ref{subsec:s5-characteristic} reduced the characteristic components to the following half wave equations
\begin{equation}\label{keyhalfwave}
 (i\partial_t-\sigma|D|)z_\sigma
    =V_sz_\sigma+F_\sigma,\qquad
 \norm{F_\sigma}_Y+\|z_\sigma\|_X\lesssim M.
\end{equation}
The estimate we need is stated below. 

\begin{proposition}
\label{prop:s4-free-forced}
Fix $\sigma\in\{+1,-1\}$ and a compact spatial Fourier annulus
$\Omega_0$ away from zero. Suppose $y\in C(\R;L^2_x)$ has
spatial Fourier support in $\Omega_0$ and satisfies
\begin{equation}\label{eq:s4-forced-equation}
 (i\partial_t-\sigma|D|)y=F,\qquad F\in Y,
\end{equation}
in distributions. If $2<p<\infty$, $2\le q<\infty$, and
$1/p+1/q\le1/2$, then
\begin{equation}\label{eq:s4-free-forced}
 \norm y_{L^p_tL^q_x}
 \le C_{\Omega_0,p,q}\bigl(\norm{y(0)}_{L^2}+\norm F_Y\bigr).
\end{equation}
\end{proposition}

\begin{proof}
Let \(U_\sigma(t)=e^{-it\sigma|D|}\). Choose a real-valued function
\(Q\in C_c^\infty((0,\infty))\) such that \(Q\equiv 1\) on a
neighborhood of the radial frequencies in \(\Omega_0\),
and define \(Q(D)=Q(|D|)\). Since \(Q(D)^2y=y\) and
\(Q(D)\) commutes with the operator \(i\partial_t-\sigma|D|\), applying \(Q(D)^2\) to the
equation yields
\[
                         Q(D)^2F=F.
\]

We begin with the local-energy estimate for the free
wave equation.
By \cite[Lemma~2.2, (2.2)]{KSS}, every solution of
the homogeneous free wave equation satisfies
\[
 \|v'\|_{L^2([0,T]\times B_1)}
 \lesssim \|v'(0)\|_{L^2},
 \qquad
 v'=(\partial_t v,\nabla_xv),
 \qquad (\partial_t^2-\Delta)v=0,
\]
uniformly in \(T>0\). Letting \(T\to\infty\), rescaling
space and time, and applying the same estimate to \(v(-t,x)\)
give
\[
 \|\partial_t v\|_{L^2(\mathbb R\times B_R)}
 \lesssim R^{1/2}
 \bigl(\|\nabla v(0)\|_{L^2}+\|\partial_t v(0)\|_{L^2}\bigr).
\]
Apply this to
\[
                  v(t)=U_\sigma(t)|D|^{-1}Q(D)h.
\]
This is a free wave, and
\[
 \partial_t v=-i\sigma U_\sigma(t)Q(D)h,
 \qquad
 \|\nabla v(0)\|_{L^2}=\|\partial_t v(0)\|_{L^2}=\|Q(D)h\|_{L^2}.
\]
Consequently,
\begin{equation}\label{eq:free-local-energy}
 \|\ind_{B_R}U_\sigma(t)Q(D)h\|_{L^2_tL^2_x}
 \lesssim_Q R^{1/2}\|h\|_{L^2}.
\end{equation}
All these estimates hold componentwise for spinors.

Let \(A\) denote either \(B_1\) or a dyadic shell \(A_R\),
and define \(w_{B_1}=1\), \(w_{A_R}=R^{1/2}\).
Since \(A_R\subset B_{2R}\), duality in
\eqref{eq:free-local-energy} gives
\[
 \left\|\int_{\mathbb R}U_\sigma(-s)Q(D)
                      \ind_A G(s)\,ds\right\|_{L^2}
 \lesssim_Q w_A\|G\|_{L^2_tL^2_x(A)}.
\]

The fixed-frequency homogeneous Strichartz estimate
\cite[Theorem~1.2]{KT} now yields
\[
 \left\|\int_{\mathbb R}U_\sigma(t-s)Q(D)^2
                      \ind_A G(s)\,ds\right\|_{L^p_tL^q_x}
 \lesssim_{Q,q,p} w_A\|G\|_{L^2_tL^2_x(A)}.
\]
By applying the  Banach-valued Christ--Kiselev lemma
\cite[Lemma~3.1]{SmithSogge} and by Summing the resulting estimates over the unit ball and the
dyadic shells, we obtain
\[
 \left\|\int_0^tU_\sigma(t-s)F(s)\,ds
       \right\|_{L^p_tL^q_x}
 \lesssim
 \|F\|_{L^2_tL^2_x(B_1)}
 +\sum_R R^{1/2}\|F\|_{L^2_tL^2_x(A_R)}
 =\|F\|_Y.
\]
The factor \(Q(D)^2\) is retained in each shell operator
throughout the summation, after which \(Q(D)^2F=F\) applies.

\begin{comment}
We apply the Banach-valued Christ--Kiselev lemma
\cite[Lemma~3.1]{SmithSogge} with input space \(L^2_x\),
output space \(L^p_x\), and time exponents \(2<q\).
Its kernel is
\[
                  U_\sigma(t-s)Q(D)^2\ind_A.
\]
The compact Fourier support ensures that this kernel
is continuous as an operator from \(L^2_x\) to \(L^p_x\).
Consequently, the preceding estimate extends to both the retarded and advanced integrals.

For \(t\ge0\), apply the retarded estimate to
\(\ind_{\{s\ge0\}}F\); for \(t\le0\), apply the advanced
estimate to \(\ind_{\{s\le0\}}F\). Summing the resulting estimates over the unit ball and the
dyadic shells, we obtain
\[
 \left\|\int_0^tU_\sigma(t-s)F(s)\,ds
       \right\|_{L^p_tL^q_x}
 \lesssim
 \|F\|_{L^2_tL^2_x(B_1)}
 +\sum_R R^{1/2}\|F\|_{L^2_tL^2_x(A_R)}
 =\|F\|_Y.
\]
The factor \(Q(D)^2\) is retained in each shell operator
throughout the summation, after which \(Q(D)^2F=F\) applies.
This identification is justified by
\(Y\subset L^2_tL^2_x\): the shell sums converge in
\(L^1([-T,T];L^2_x)\), and hence their Duhamel integrals
converge in \(C([-T,T];L^2_x)\) for every finite \(T\).
The shell bounds also give convergence in \(L^p_tL^p_x\),
so the two limits coincide.
\end{comment}

Finally, since \(F\in L^1_{\mathrm{loc}}(\mathbb R;L^2_x)\) and \(|D|\) is bounded on the fixed Fourier annulus, by the Duhamel formula we get 
\[
 y(t)=U_\sigma(t)y(0)
       -i\int_0^tU_\sigma(t-s)F(s)\,ds.
\]
Then, by the standard Strichartz estimate, see \cite{KT}, and the previous estimate we establish \eqref{eq:s4-free-forced}.
\end{proof}

\subsection{Conic gauges}
\label{subsec:s5-conic}

\begingroup
To apply Proposition~\ref{prop:s4-free-forced} to
\eqref{keyhalfwave}, we must remove $V_s$ while leaving
forcing in $Y$. Indeed, for each outer dyadic shell,
\begin{equation}\label{eq:s5-obstruction}
 R^{1/2}\norm{V_sz_\sigma}_{L^2_tL^2_x(A_R)}
 \lesssim R^{-1/2}\norm{z_\sigma}_{L^2_tL^2_x(A_R)}
 \lesssim\norm{z_\sigma}_X.
\end{equation}
The right-hand side has no decay as $R$ increases, so the
$X$ bound alone does not control $\norm{V_sz_\sigma}_Y$.
This is the obstruction that the gauges must overcome.

Set
\begin{equation}\label{eq:s5-conic-coordinate}
 \omega=\xi/|\xi|,\qquad
 \zeta=\frac{x\cdot\omega}{\langle x\rangle}.
\end{equation}
For an operator with leading symbol $e^{-i\phi}$, the
transport equation that cancels $V_s$ is
\[
 \sigma\omega\cdot\nabla_x\phi
             =\frac{\nu}{\langle x\rangle}=-V_s.
\]
\par
\endgroup
For
$\varepsilon\in\{+1,-1\}$, we thus define
\begin{equation}\label{eq:s5-phase}
 \phi_{\sigma,\varepsilon}(x,\xi)
 =\sigma\varepsilon\nu
       \log\bigl(\langle x\rangle
                         +\varepsilon x\cdot\omega\bigr).
\end{equation}
\begingroup
Since
$\omega\cdot\nabla_x\langle x\rangle
 =(x\cdot\omega)/\langle x\rangle$, we have
\[
 \omega\cdot\nabla_x
     \log(\langle x\rangle+\varepsilon x\cdot\omega)
       =\frac{\zeta+\varepsilon}
              {\langle x\rangle(1+\varepsilon\zeta)}
       =\frac{\varepsilon}{\langle x\rangle}.
\]
Consequently, for both choices of $\varepsilon$,
\begin{equation}\label{eq:s5-transport}
 \sigma\omega\cdot\nabla_x\phi_{\sigma,\varepsilon}
       =\frac{\nu}{\langle x\rangle}=-V_s,\qquad
 \omega\cdot\nabla_x\zeta
       =\frac{1-\zeta^2}{\langle x\rangle}.
\end{equation}
Notice that in the above the sign $\sigma$ selects the free half-wave; $\varepsilon$
selects one of two gauges for that half-wave. Although each
phase is smooth at every finite $x$, its frequency derivatives
are not uniformly controlled as
$\zeta\to-\varepsilon$ at large radius. The two cones keep
each gauge away from this direction, which is necessary for
the symbol bounds of Definition~\ref{def:s5-symbol-classes}.
\par
\endgroup

Choose
a smooth $q_+:\R\to[0,1]$ with $q_+(\zeta)=0$ for
$\zeta\le-1/4$ and $q_+(\zeta)=1$ for $\zeta\ge1/4$, and set
$q_-=1-q_+$. Notice that we have 
\begin{equation}\label{eq:s5-phase-decomposition}
 \phi_{\sigma,\varepsilon}
 =\sigma\varepsilon\nu
   \bigl(\log\langle x\rangle+\log(1+\varepsilon \zeta)\bigr),
 \qquad 1+\varepsilon \zeta\ge3/4
       \quad\text{on }\supp q_\varepsilon.
\end{equation}
The first logarithm is independent of $\xi$, and the
second has uniformly bounded frequency derivatives with respect on $\xi$
on this support. 

The operator calculus in Subsection~\ref{subsec:operator-calculus}
also requires compact frequency support. Choose two radial cutoffs
$\chi_0,\chi_1\in C_c^\infty(\R^3\setminus\{0\})$
such that
\begin{equation}\label{eq:s5-cutoffs}
 \chi_0=1\ \text{near }\supp\psi(|\cdot|),
 \qquad
 \chi_1=1\ \text{near }\supp\chi_0.
\end{equation}
Notice that $\chi_0z_\sigma=z_\sigma$ therefore does not remove any part of
$z_\sigma$, but it keeps the gauge symbol in a fixed input
frequency annulus. Define
\begin{equation}\label{eq:s5-gauge}
 b_{\sigma,\varepsilon}(x,\xi)
   =\chi_0(\xi)q_\varepsilon(\zeta)
                         e^{-i\phi_{\sigma,\varepsilon}},
 \quad B_{\sigma,\varepsilon}
                         =\Op(b_{\sigma,\varepsilon}),
 \quad y_{\sigma,\varepsilon}
                         =\chi_1(D)B_{\sigma,\varepsilon}z_\sigma.
\end{equation}
Because $B_{\sigma,\varepsilon}$ depends on $x$, its
output need not retain the input Fourier support. The
outer multiplier $\chi_1(D)$ supplies the fixed output
annulus required by the free half-wave estimate.

\begingroup
The two fields for a fixed $\sigma$ need not sum to $z_\sigma$.
Reconstruction uses inverse symbols supported on the same safe
cones. Put $Q(\zeta)=q_+(\zeta)^2+q_-(\zeta)^2\ge1/2$.
The relevant leading-symbol identity is
\begin{equation}\label{recbase}
 \sum_{\varepsilon=\pm1}
 \left(\frac{q_\varepsilon(\zeta)}{Q(\zeta)}
                       e^{i\phi_{\sigma,\varepsilon}}\right)
 \left(q_\varepsilon(\zeta)e^{-i\phi_{\sigma,\varepsilon}}\right)
 =1.
\end{equation}

Differentiating $q_\varepsilon$ in the transport direction
produces $q_\varepsilon'(\zeta)(1-\zeta^2)/\langle x\rangle$.
The next proposition isolates this term. All other errors
are controlled immediately by
Lemma~\ref{lem:s5-local-operators}; the transition itself
requires Lemma~\ref{lem:s5-angular-transition}.
\par
\endgroup

\begin{proposition}
\label{prop:s5-gauge-equation}
For each $\sigma,\varepsilon\in\{+1,-1\}$, the field
$y_{\sigma,\varepsilon}$ in \eqref{eq:s5-gauge} has 
Fourier support in $\supp\chi_1$, belongs to
$C(\R;L^2_x)$, and satisfies
\begin{equation}\label{eq:s5-gauge-energy}
 \norm{y_{\sigma,\varepsilon}(0)}_{L^2}\lesssim M.
\end{equation}
There is a symbol $r_{2,\sigma,\varepsilon}\in\mathsf S_2$,
uniformly in $L$, such that
\begin{equation}\label{eq:s5-gauge-equation}
 (i\partial_t-\sigma|D|)y_{\sigma,\varepsilon}
 =\chi_1(D)\bigl(
      B_{\sigma,\varepsilon}F_\sigma
     +\Op(g_{\sigma,\varepsilon})z_\sigma
     +\Op(r_{2,\sigma,\varepsilon})z_\sigma
              \bigr),
\end{equation}
where
\begin{equation}\label{eq:s5-transition-symbol}
 g_{\sigma,\varepsilon}(x,\xi)
 =i\sigma\chi_0(\xi)e^{-i\phi_{\sigma,\varepsilon}(x,\xi)}
       q'_\varepsilon(\zeta)\frac{1-\zeta^2}{\langle x \rangle}
\end{equation}
and
\begin{equation}\label{eq:s5-controlled-forcing}
 \norm{\chi_1(D)B_{\sigma,\varepsilon}F_\sigma}_Y
 +\norm{\chi_1(D)\Op(r_{2,\sigma,\varepsilon})z_\sigma}_Y
 \lesssim M.
\end{equation}
\end{proposition}

\begin{proof}
Fix $\sigma,\varepsilon$. In order to enlighten the notations in this proof we  abbreviate
$z=z_\sigma$, $F=F_\sigma$,
$\phi=\phi_{\sigma,\varepsilon}$,
$b=b_{\sigma,\varepsilon}$, and
$B=B_{\sigma,\varepsilon}$.

We first check the bounds needed to use the operator calculus.
On the fixed annulus $\supp\chi_0$,
\[
 |\partial_x^\alpha\partial_\xi^\beta \zeta|
       \lesssim_{\alpha,\beta}
                         \langle x\rangle^{-|\alpha|}.
\]
On $\supp q_\varepsilon$, we have
$1+\varepsilon \zeta\ge3/4$. The decomposition
\eqref{eq:s5-phase-decomposition} therefore controls
all derivatives of $\log(1+\varepsilon \zeta)$ (the term
$\log\langle x\rangle$ is independent of $\xi$).
Since $|e^{-i\phi}|=1$, the product rule gives
$b\in\mathsf S_0$, with bounds independent of $L$.
Since $u(t)=e^{-it\Dnu}g$ is continuous in $L^2_x$
and $T_\sigma$ is $L^2_x$-bounded,
$z_\sigma\in C(\R;L^2_x)$ and
$\norm{z_\sigma(0)}_2\lesssim M$.
The time-independent operator
$\chi_1(D)B_{\sigma,\varepsilon}$ is bounded on $L^2_x$
by Lemma~\ref{lem:s5-local-operators}. Applying it to
$z_\sigma(0)$ proves \eqref{eq:s5-gauge-energy};
applying it to $z_\sigma(t)-z_\sigma(t_0)$ proves
$y_{\sigma,\varepsilon}\in C(\R;L^2_x)$.

Because the gauge is time independent, applying it to
\eqref{eq:s5-z-equation} gives the exact identity
\begin{equation}\label{eq:s5-preconjugation}
(i\partial_t-\sigma|D| )y_{\sigma,\varepsilon}
 =\chi_1(D)\bigl(BF+BV_sz+[B,\sigma|D|]z\bigr).
\end{equation}
The localized half-wave commutator
\eqref{eq:s5-localized-commutator} and the potential formula
\eqref{eq:s5-local-potential} give
\[
 \chi_1(D)\bigl(BV_sz+[B,\sigma|D|]z\bigr)
 =\chi_1(D)\Bigl[
    \Op\bigl(V_sb+i\sigma\omega\cdot\nabla_xb\bigr)z
       +\Op(r_{2,\sigma,\varepsilon})z\Bigr],
 \qquad r_{2,\sigma,\varepsilon}\in\mathsf S_2.
\]

It remains to identify the leading symbol. Differentiating
$b=\chi_0q_\varepsilon(\zeta)e^{-i\phi}$ gives
\begin{align*}
 V_sb+i\sigma\omega\cdot\nabla_xb
 =\chi_0e^{-i\phi}\Big[
  &q_\varepsilon(\zeta)
       \bigl(V_s+\sigma\omega\cdot\nabla_x\phi\bigr)+i\sigma q'_\varepsilon(\zeta)
                         \omega\cdot\nabla_x\zeta\Big].
\end{align*}
The first term vanishes by \eqref{eq:s5-transport} because of our choice of the gauge. The second is
\[
 i\sigma\chi_0e^{-i\phi}q'_\varepsilon(\zeta)
                    \frac{1-\zeta^2}{\langle x\rangle}
       =g_{\sigma,\varepsilon}.
\]
This proves \eqref{eq:s5-gauge-equation}.

Finally, $B$ and $\chi_1(D)$ are bounded on $Y$
because their symbols are in $\mathsf S_0$, while
$\Op(r_{2,\sigma,\varepsilon})$ maps $X$ to $Y$.
Consequently,
\[
 \norm{\chi_1(D)BF}_Y
 +\norm{\chi_1(D)\Op(r_{2,\sigma,\varepsilon})z}_Y
 \lesssim \norm F_Y+\norm z_X\lesssim M,
\]
which proves \eqref{eq:s5-controlled-forcing}.
\end{proof}

The proposition thus isolates the only unresolved term: 
the transition symbol $g_{\sigma,\varepsilon}$ has only
$\langle x\rangle^{-1}$ decay, so its $Y$ bound requires the
high-angular argument of Subsection~\ref{subsec:s5-transition}.

\subsection{The critical conic-transition estimate}
\label{subsec:s5-transition}

\begingroup
The final ingredient we need is thus to prove a $Y$ bound on the critical term $\Op(g_{\sigma,\varepsilon})z_\sigma$ with $g_{\sigma,\varepsilon}$ given by \eqref{eq:s5-transition-symbol}. 
The decisive information we need to exploit is its transverse
factor $1-\zeta^2$. We express this factor through orbital
angular momentum and use \eqref{eq:angular-gradient}
to identify the resulting second derivative with
$-\Delta_{\mathbb S^2}$. The weighted estimate
\eqref{eq:s3-transition-weight} then pays for both angular
derivatives uniformly in $L$. This is what we prove in the following
\par
\endgroup

\begin{proposition}
\label{lem:s5-angular-transition}
For every $\sigma,\varepsilon\in\{+1,-1\}$,
\begin{equation}\label{eq:s5-transition-estimate}
 \norm{\Op(g_{\sigma,\varepsilon})z_\sigma}_Y
 \le CM,
\end{equation}
with a constant independent of the angular scale $L$.
\end{proposition}

\begin{proof}
Let us recall that
\[
 g_{\sigma,\varepsilon}(x,\xi)
 =i\sigma\chi_0(\xi)e^{-i\phi_{\sigma,\varepsilon}(x,\xi)}
   q'_\varepsilon(\zeta)\frac{1-\zeta^2}{\langle x\rangle}.
\]
Since $|\omega|=1$ we the the following identity
\begin{equation}\label{eq:s5-transverse}
 \frac{1-\zeta^2}{\langle x\rangle}
 =\frac{1}{\langle x\rangle^3}
  +\frac{|x\times\xi|^2}
         {\langle x\rangle^3|\xi|^2}.
\end{equation}
Consequently,
\[
 g_{\sigma,\varepsilon}=a_{3,\sigma,\varepsilon}
       +c_{\sigma,\varepsilon}|x\times\xi|^2,
\]
where
$a_{3,\sigma,\varepsilon}\in\mathsf S_3$ and
\begin{equation}\label{eq:s5-c3}
 c_{\sigma,\varepsilon}(x,\xi)
 =\frac{i\sigma\chi_0(\xi)e^{-i\phi_{\sigma,\varepsilon}(x,\xi)}
                    q'_\varepsilon(\zeta)}
        {\langle x\rangle^3|\xi|^2},
 \qquad
 C_{3,\sigma,\varepsilon}=\Op(c_{\sigma,\varepsilon}).
\end{equation}
The support of $q'_\varepsilon$ lies in $|\zeta|\le1/4$,
and $\chi_0$ is supported away from $\xi=0$; hence
$c_{\sigma,\varepsilon}\in\mathsf S_3$.
The angular identity \eqref{eq:s5-local-angular}, together
with \eqref{eq:angular-gradient}, now gives
\begin{equation}\label{eq:s5-factorization}
 \Op(g_{\sigma,\varepsilon})
 =C_{3,\sigma,\varepsilon}(-\Delta_{\mathbb S^2})
   +\Op(\widetilde r_{2,\sigma,\varepsilon}),
 \qquad
 \widetilde r_{2,\sigma,\varepsilon}\in\mathsf S_2.
\end{equation}
In particular, the operator bounds of
Lemma~\ref{lem:s5-local-operators} reduce the desired estimate to
\[
 \norm{\Op(g_{\sigma,\varepsilon})z_\sigma}_Y
 \lesssim
 \norm{\langle x\rangle^{-3}(-\Delta_{\mathbb S^2})z_\sigma}_Y
 +\norm{z_\sigma}_X.
\]
The first term uses the weighted mapping
\eqref{eq:s5-local-S3}; the second uses
\eqref{eq:s5-local-S2}.

Therefore the application of estimate \eqref{eq:s3-transition-weight} concludes the proof.

\end{proof}

\begin{remark}
Let us comment on the result above, as this provides the decisive step that allows to overcome the critical decay.
The $X$ bound alone gives, on each dyadic shell $A_R$,
\[
 R^{1/2}\norm{V_sz_\sigma}_{L^2_tL^2_x(A_R)}
 \lesssim R^{1/2}R^{-1}
             \norm{z_\sigma}_{L^2_tL^2_x(A_R)}
 \lesssim M.
\]
This bound has no decay in $R$, so it does not yield a
summable estimate in $Y$. For the transition term,
\eqref{eq:s5-transverse} trades two angular derivatives for
two additional powers of spatial decay. Indeed,
\eqref{eq:s3-filtered-angular} and $\norm{z_\sigma}_X\lesssim M$
give, for $R\ge cL/2$,
\[
 R^{1/2}
 \norm{\langle x\rangle^{-3}(-\Delta_{\mathbb S^2})z_\sigma}
       _{L^2_tL^2_x(A_R)}
 \lesssim M\frac{L^2}{R^2}.
\]
This is summable over dyadic $R\ge cL/2$ uniformly in $L$.
On the remaining shells, \eqref{eq:s3-filtered-interior}
provides rapid smallness. \begingroup
This is the main gain in the high-angular argument: the
two derivatives in \eqref{eq:s5-factorization} are estimated
inside the forcing norm, and their $L^2$ cost is completely
absorbed before the angular blocks are summed. 
\par
\endgroup
\end{remark}

Combining propositions \ref{prop:s4-free-forced}, \ref{prop:s5-gauge-equation} and \ref{lem:s5-angular-transition} thus yields the following

\begin{proposition}
\label{prop:s5-gauged}
For $\sigma,\varepsilon\in\{+1,-1\}$, the fields in
\eqref{eq:s5-gauge} satisfy
\begin{equation}\label{eq:s5-gauged-summary}
 \norm{y_{\sigma,\varepsilon}(0)}_{L^2}
 +\norm{(i\partial_t-\sigma|D|)y_{\sigma,\varepsilon}}_Y
 \le CM.
\end{equation}
Consequently, whenever $2<p,q<\infty$ and
$1/p+1/q\le1/2$,
\begin{equation}\label{eq:s5-y-mixed}
 \norm{y_{\sigma,\varepsilon}}_{L^p_tL^q_x}
 \le C_{p,q}M,
\end{equation}
uniformly in $L$.
\end{proposition}

\begin{proof}
The first term in \eqref{eq:s5-gauged-summary} follows
from \eqref{eq:s5-gauge-energy}. In the gauged equation
\eqref{eq:s5-gauge-equation}, the terms involving
$B_{\sigma,\varepsilon}F_\sigma$ and
$r_{2,\sigma,\varepsilon}\in\mathsf S_2$ are controlled
in $Y$ by  Lemma~\ref{lem:s5-local-operators}. The transition term
is controlled by \eqref{eq:s5-transition-estimate}.
Since $\chi_1(D)$ is bounded on $Y$, this proves
\begin{equation}\label{eq:s5-free-forcing}
 \norm{(i\partial_t-\sigma|D|)y_{\sigma,\varepsilon}}_Y
 \lesssim M.
\end{equation}
The outer multiplier in \eqref{eq:s5-gauge} confines the
spatial Fourier support of $y_{\sigma,\varepsilon}$ to
$\supp\chi_1$. Proposition~\ref{prop:s4-free-forced}
therefore applies, giving \eqref{eq:s5-y-mixed}.
\end{proof}

\subsection{Reconstruction and conclusion}
\label{subsec:s5-reconstruction}

\begingroup
Proposition~\ref{prop:s5-gauged} gives Strichartz estimates for 
$y_{\sigma,+}$ and $y_{\sigma,-}$: we now need to transfer them back to 
$z_\sigma$ using the conically supported inverse in
\eqref{recbase}. The weight $q_\varepsilon/Q$ is essential:
an uncut inverse phase would lose the uniform frequency
derivative bounds near the excluded direction.
The cancellation of the leading symbols leaves an
$\mathsf S_1$ remainder. By \eqref{eq:s5-local-S1}, that
remainder is controlled directly in $L^2_tH^2_x$.
Thus reconstruction does not require an operator norm
smaller than one or an iterative inversion.
\par
\endgroup

\begin{proposition}
\label{prop:s5-reconstruct-regular}
For each sign $\sigma$ there are operators
$A_{\sigma,\varepsilon}$ and $R_{1,\sigma}$ such that
\begin{equation}\label{eq:s5-reconstruction}
 z_\sigma=\sum_{\varepsilon=\pm1}
       A_{\sigma,\varepsilon}y_{\sigma,\varepsilon}
                   -R_{1,\sigma}z_\sigma.
\end{equation}
The $A_{\sigma,\varepsilon}$ are bounded on $L^q_x$ for
$1\le q\le\infty$, uniformly in $L$, while
\begin{equation}\label{eq:s5-regular-errors}
 \norm{R_{1,\sigma}z_\sigma}_{L^2_tH^2_x}\le CM.
\end{equation}
In particular, for every $2\le p,q\le\infty$,
\begin{equation}\label{eq:s5-regular-mixed}
 \norm{R_{1,\sigma}z_\sigma}_{L^p_tL^q_x}
 \le C_{p,q}M.
\end{equation}
\end{proposition}

\begin{proof}
Fix $\sigma$ and set
\[
 Q(\zeta)=q_+(\zeta)^2+q_-(\zeta)^2.
\]
Since $q_++q_-=1$ and $0\le q_\varepsilon\le1$,
we have $Q(\zeta)\ge1/2$. Define
\begin{equation}\label{eq:s5-reconstruction-symbols}
 a_{\sigma,\varepsilon}(x,\xi)
   =\chi_1(\xi)\frac{q_\varepsilon(\zeta)}{Q(\zeta)}
                       e^{i\phi_{\sigma,\varepsilon}(x,\xi)},
 \qquad
 A_{\sigma,\varepsilon}
   =\Op(a_{\sigma,\varepsilon}).
\end{equation}
The quotient $q_\varepsilon/Q$ has the same support as 
$q_\varepsilon$; hence $1+\varepsilon \zeta\ge3/4$
on its support, and the phase bounds from
Subsection~\ref{subsec:s5-conic} give $a_{\sigma,\varepsilon}\in\mathsf S_0$.
Lemma~\ref{lem:s5-local-operators} therefore bounds
$A_{\sigma,\varepsilon}$ on $L^q_x$ for
$1\le q\le\infty$.
We now apply the composition rule \eqref{eq:s5-compose-zero}
to $A_{\sigma,\varepsilon}\chi_1(D)B_{\sigma,\varepsilon}$:
the leading symbols satisfy
\[
 \sum_{\varepsilon=\pm1}
       a_{\sigma,\varepsilon}\chi_1
                       b_{\sigma,\varepsilon}
 =\chi_1^2\chi_0
       \frac{q_+^2+q_-^2}{Q}
 =\chi_0,
\]
where the last equality uses $\chi_1=1$ on
$\supp\chi_0$. The composition errors belong to
$\mathsf S_1$. Thus
\begin{equation}\label{eq:s5-reconstruction-identity}
 \sum_{\varepsilon=\pm1}A_{\sigma,\varepsilon}
       \chi_1(D)B_{\sigma,\varepsilon}
  =\chi_0(D)+R_{1,\sigma},
 \qquad
 R_{1,\sigma}=\Op(r_{1,\sigma}),
 \quad r_{1,\sigma}\in\mathsf S_1.
\end{equation}
Since $\chi_0(D)z_\sigma=z_\sigma$, applying this identity
to $z_\sigma$ proves \eqref{eq:s5-reconstruction}.

Finally, the $\mathsf S_1$ mapping estimate \eqref{eq:s5-local-S1} and
\eqref{eq:s3-weights} give
\begin{equation}\label{eq:s5-reconstruction-H2}
 \norm{R_{1,\sigma}z_\sigma}_{L^2_tH^2_x}
 \lesssim\norm{\langle x\rangle^{-1}z_\sigma}_{L^2_tL^2_x}
 \lesssim\norm{z_\sigma}_X\lesssim M.
\end{equation}
The operator $R_{1,\sigma}$ is time independent, so its
output retains the compact temporal Fourier support of
$z_\sigma$. 

Standard Sobolev embeddings finally yield
\eqref{eq:s5-regular-mixed}.
\end{proof}

We are finally in position to prove Theorem \ref{prop:s5-high-all}.

\begin{proof}[Proof of Theorem~\ref{prop:s5-high-all}]
Let $g$ satisfy \eqref{eq:s5-data} and fix
$2<p,q<\infty$ with $1/p+1/q\le1/2$.
The decompositions \eqref{eq:s5-final-decomposition}
and \eqref{eq:s5-reconstruction} give
\[
 u=u_{\mathrm{off}}
   +\sum_{\sigma=\pm1}\sum_{\varepsilon=\pm1}
       A_{\sigma,\varepsilon}y_{\sigma,\varepsilon}
   -\sum_{\sigma=\pm1}R_{1,\sigma}z_\sigma.
\]
Lemma~\ref{lem:s5-off-characteristic},
\eqref{eq:s5-y-mixed}, and
Proposition~\ref{prop:s5-reconstruct-regular} yield
\[
\begin{aligned}
 \norm{u}_{L^p_tL^q_x}
 &\le \norm{u_{\mathrm{off}}}_{L^p_tL^q_x}
   +\sum_{\sigma,\varepsilon}
       \norm{A_{\sigma,\varepsilon}
                    y_{\sigma,\varepsilon}}_{L^p_tL^q_x}
   +\sum_\sigma
       \norm{R_{1,\sigma}z_\sigma}_{L^p_tL^q_x} \\
 &\lesssim
    \norm{u_{\mathrm{off}}}_{L^p_tL^q_x}
   +\sum_{\sigma,\varepsilon}
       \norm{y_{\sigma,\varepsilon}}_{L^p_tL^q_x}
   +\sum_\sigma
       \norm{R_{1,\sigma}z_\sigma}_{L^p_tL^q_x}
 \lesssim M
\end{aligned}
\]
and  $M=\norm g_{L^2}$, this concludes the proof.
\end{proof}

\section{Strichartz estimates: Proof of Theorem~\ref{thm:s1-mixed}}
\label{sec:completion}\label{sec:mixed-range}

\begingroup
Theorem~\ref{prop:s5-high-all} controls the full spatial
$L^q_x$ norm on each high-angular block at fixed Coulomb energy,
with a constant independent of the angular scale. We now combine these estimates in two steps. 
\begin{enumerate}
    \item First, a finite-channel argument
and a spherical square function give the fixed-energy estimate
of Proposition~\ref{prop:s6-unit}. The lowest channels introduce
the restriction $q<q_\nu$. 
\item Second, dilation and a temporal
square function sum the Coulomb energy scales with the precise regularity exponent $s=3/2-1/p-3/q$.
\end{enumerate}
The role of these two classical square functions is to preserve
the gain obtained in the high-angular argument. The conic
transition estimate of Section~\ref{sec:high-angular-gauge}
has already paid for the angular factor $L^2$ by spatial decay
and interior smallness. Angular synthesis must therefore use
an $\ell^2$ sum, rather than reintroduce an angular Sobolev
weight. 
\par
\endgroup

\subsection{The fixed-energy estimate}\label{subsec:fixed-energy}

We first prove the following estimate.

\begin{proposition}\label{prop:s6-unit}
Let $|\nu|<1$ and $0<a<b<\infty$. If $(p,q)$ satisfies
\begin{equation*}
 2<p<\infty,\qquad 2<q<\infty,\qquad
 \frac1p+\frac1q\le\frac12,\qquad q<q_\nu,
\end{equation*}
and $g=\ind_{[a,b]}(|\Dnu|)g\in L^2$, then
\begin{equation}\label{eq:s7-unit}
 \norm{e^{-it\mathcal{D}_\nu}g}_{L^p_tL^q_x}
 \le C_{\nu,a,b,p,q}\norm g_{L^2}.
\end{equation}
\end{proposition}

Theorem~\ref{prop:s5-high-all} gives an estimate when the
datum lies in one high-angular block. To prove
\eqref{eq:s7-unit}, we must allow the datum to occupy every
angular channel. We separate finitely many low channels from
the high channels and then sum the resulting estimates.

Choose $J_0\ge2$ so that $2^{J_0-1}\ge L_0$, where $L_0$ is the
threshold in Theorem~\ref{prop:s5-high-all}, and set
\begin{equation}\label{eq:s6-angular-projections}
 P_*=\ind_{[1,2^{J_0})}(|K|),\qquad
 P_j=\ind_{[2^j,2^{j+1})}(|K|),\quad j\ge J_0.
\end{equation}
Thus $P_*$ contains finitely many channels, while each $P_j$
is a block to which Theorem~\ref{prop:s5-high-all} applies.
These projections commute with the Coulomb flow, and
orthogonality of the data gives
\begin{equation}\label{eq:s6-angular-orth}
 \norm{P_*g}_{L^2}^2+\sum_{j\ge J_0}\norm{P_jg}_{L^2}^2=\norm g_{L^2}^2.
\end{equation}
We use the following notation
$$u_*=e^{-it\mathcal{D}_\nu}P_*g,\qquad u_j=e^{-it\mathcal{D}_\nu}P_jg.$$
Section~\ref{sec:high-angular-gauge} provides the bounds
for each $u_j$ uniformly in $j$.
Now we prove the bound for $u_*$: this is the following
\begin{lemma}\label{lem:s7-low}
Let $3<q<q_\nu$ and $2<p<\infty$ satisfy
$1/p+1/q\le1/2$. If
$g=\ind_{[a,b]}(|\Dnu|)g\in L^2$, then
\[
 \norm{e^{-it\mathcal{D}_\nu}P_*g}_{L^p_tL^q_x}
 \le C_{\nu,a,b,p,q}\norm{P_*g}_{L^2}.
\]
\end{lemma}

\begin{proof}
Let $P_{<2}=\ind_{\{1\}}(|K|)$ and $s=\frac32-\frac1p-\frac3q>0$.
Because $P_*$ contains only finitely many angular channels, for any function $H$ such that $H=P_*H$ we have
\[
 \norm{H}_{L^q(\mathbb S^2)}
 \le C_{J_0,q}
       \norm{H}_{L^2(\mathbb S^2)}
\]
In addition, wave admissibility implies
\[
 \frac1p+\frac2q
 \le\frac12+\frac1q<1.
\]

\begingroup
We use \cite[Theorem~2, estimates (8)--(9)]{Danesi}.
For $|\nu|<\sqrt{15}/4$ it applies to $h=P_*g$.
For $\sqrt{15}/4\le|\nu|<1$, we use its Dirac-nonradial clause with
$h=(P_*-P_{<2})g$, which  precisely removes the
$|\kappa|=1$ channels. 
In both cases, commutation of the angular and spectral
projections preserves the energy support, and hence
\[
 \norm{e^{-it\Dnu}h}_{L^p_tL^q_{\varrho^2\dd\varrho}L^2_\omega}
 \lesssim \norm{|\Dnu|^s h}_{L^2}
 \le b^s\norm h_2.
\]
The flow preserves the finite angular subspace. The
finite-dimensional angular inequality therefore gives
\[
 \norm{e^{-it\Dnu}h}_{L^p_tL^q_x}
 \le C_{\nu,a,b,p,q,J_0}\norm h_{L^2}.
\]
\par
\endgroup

It remains to consider $g_1=P_{<2}g$ when
$\sqrt{15}/4\le|\nu|<1$. In this case
$\gamma_\nu=\sqrt{1-\nu^2}\le1/4$ and
$3<q<q_\nu\le4$. Fix one channel $(\kappa,m)$ with
$|\kappa|=1$, denote its radial solution by
$v_{\kappa,m}(t,\varrho)$, and put
$M_{\kappa,m}=\norm{g_{\kappa,m}}_{L^2(\varrho^2\dd\varrho)}$.
\begingroup
Write $h_{\kappa,m,\epsilon}$ for the two spectral
coefficients. With the normalization of
\eqref{eq:flow-representation}, Plancherel in time gives
\[
 \norm{v_{\kappa,m}(\cdot,\varrho)}_{L^2_t}^2
 =2\pi\sum_{\epsilon=\pm1}\int_a^b
       |\Psi_{\kappa,\epsilon}(E\varrho)|^2
       |h_{\kappa,m,\epsilon}(E)|^2E^4\,\dd E.
\]
The two energy signs have disjoint temporal Fourier supports,
so there is no cross term. Spectral unitarity gives
$M_{\kappa,m}^2=\sum_\epsilon\int_a^b
|h_{\kappa,m,\epsilon}(E)|^2E^2\,\dd E$.
Since $E\in[a,b]$, the fixed-channel bounds
\eqref{eq:fixed-eigenfunctions} imply
\[
 \norm{v_{\kappa,m}(\cdot,\varrho)}_{L^2_t}
 \le C_{\nu,a,b}M_{\kappa,m}
 \begin{cases}
  \varrho^{\gamma_\nu-1},&0<\varrho\le1,\\
  \varrho^{-1},&\varrho\ge1.
 \end{cases}
\]
Changing the transition radii by the fixed factors $a,b$
only changes the constant. For each fixed $\varrho$, the time Fourier transform of
$v_{\kappa m}(\cdot,\varrho)$ is supported in
$S=[-b,-a]\cup[a,b]$: in the spectral representation, its
time dependence consists only of factors $e^{-it\epsilon E}$
with $E\in[a,b]$. Fourier inversion, Cauchy--Schwarz, and
Plancherel therefore give
\[
 \norm{v_{\kappa m}(\cdot,\varrho)}_{L^\infty_t}
 \le \left(\frac{|S|}{2\pi}\right)^{1/2}
      \norm{v_{\kappa m}(\cdot,\varrho)}_{L^2_t}.
\]
Interpolating between $L^2_t$ and $L^\infty_t$ yields
\[
 \norm{v_{\kappa m}(\cdot,\varrho)}_{L^p_t}
 \lesssim_{a,b,q}
 \norm{v_{\kappa m}(\cdot,\varrho)}_{L^2_t},
 \qquad 2\le q\le\infty.
\]

\par
\endgroup
Wave admissibility and $q\le4$ give
$p\ge 2q/(q-2)\ge q$. Minkowski's inequality now yields
\[
 \begin{aligned}
 \norm{v_{\kappa,m}}_{L^p_tL^q_{\varrho^2\dd\varrho}}
 &\le
 \norm{v_{\kappa,m}}_{L^q_{\varrho^2\dd\varrho}L^p_t}\\
 &\lesssim M_{\kappa,m}
 \left(
   \int_0^1\varrho^{2+q(\gamma_\nu-1)}\dd\varrho
   +\int_1^\infty\varrho^{2-q}\dd\varrho
 \right)^{1/q}
 \lesssim M_{\kappa,m}.
 \end{aligned}
\]
The first integral converges precisely because $q<q_\nu$;
the second converges because $q>3$. There are finitely many
$|\kappa|=1$ channels: summing the resulting estimates proves the remaining bound for $g_1$.
\end{proof}

Now, these individual bounds on $u_j$ do not by themselves control
$\sum_j u_j$: summing their norms would give $\sum_j\norm{P_jg}_{L^2}$,
whereas \eqref{eq:s6-angular-orth} controls a square sum.
The following lemma is the passage from one to the other.

\begin{lemma}
\label{lem:s6-angular-synthesis}
Let $2\le p, q<\infty$ and $J_0\le M\le N$.
Suppose $v_*$ has angular support in $P_*$ and $v_j$ has
angular support in $P_j$ for $M\le j\le N$. Then
\begin{equation}\label{eq:s6-angular-synthesis}
 \norm{v_*+\sum_{j=M}^N v_j}_{L^p_tL^q_x}
 \le C_{p,q,J_0}
 \left(
   \norm{v_*}_{L^p_tL^q_x}^2
   +\sum_{j=M}^N\norm{v_j}_{L^p_tL^q_x}^2
 \right)^{1/2}.
\end{equation}
The constant is independent of $M$ and $N$.
\end{lemma}

\begin{proof}
Let $A=(-\Delta_{\mathbb S^2}+1/4)^{1/2}$ act componentwise.
Each $|\kappa|=n$ channel has scalar spherical harmonic degrees
$n-1$ and $n$. We can therefore choose real smooth spectral
cutoffs $Q_*$ and $Q_j$, with the $Q_j$ forming a dyadic family,
such that
\[
 Q_*v_*=v_*,
 \qquad Q_jv_j=v_j \quad (M\le j\le N).
\]
The smooth spherical Littlewood--Paley estimate, obtained from
the spectral multiplier theorem \cite{SS} and Khintchine's
inequality, gives
\[
 \left\|\left(|Q_*H|^2+\sum_{j=M}^N|Q_jH|^2\right)^{1/2}
 \right\|_{L^{p'}(\mathbb S^2)}
 \lesssim_{q,J_0}\|H\|_{L^{p'}(\mathbb S^2)}.
\]
Its constant is independent of $M$ and $N$.

Fix a time and radius. Since the cutoffs are self-adjoint and
fix the corresponding fields, duality and Cauchy--Schwarz give
\[
 \left\|v_*+\sum_{j=M}^Nv_j\right\|_{L^q_\omega}
 \lesssim_{q,J_0}
 \left\|\left(|v_*|^2+\sum_{j=M}^N|v_j|^2\right)^{1/2}
 \right\|_{L^q_\omega}.
\]
Taking the $L^p_tL^q_{\rho^2d\rho}$ norm, we conclude using
the triangle inequality in $L^{p/2}_tL^{q/2}_x$:
\[
\begin{aligned}
 \left\|\left(|v_*|^2+\sum_{j=M}^N|v_j|^2
       \right)^{1/2}\right\|_{L^p_tL^q_x}^{\,2}
 &=\left\||v_*|^2+\sum_{j=M}^N|v_j|^2
       \right\|_{L^{p/2}_tL^{q/2}_x}\\
 &\le \norm{v_*}_{L^p_tL^q_x}^2
       +\sum_{j=M}^N\norm{v_j}_{L^p_tL^q_x}^2.
\end{aligned}
\]
This proves \eqref{eq:s6-angular-synthesis}.
\end{proof}

\begin{proof}[Proof of Proposition~\ref{prop:s6-unit}]
First let $q>3$. Lemma~\ref{lem:s7-low} gives
\[
 \norm{u_*}_{L^p_tL^q_x}\le C\norm{P_*g}_2.
\]
For $j\ge J_0$, Theorem~\ref{prop:s5-high-all} applies to
$P_jg$ and gives, uniformly in $j$,
\[
 \norm{u_j}_{L^p_tL^q_x}\le C\norm{P_jg}_2.
\]
Consequently, Lemma~\ref{lem:s6-angular-synthesis} and
\eqref{eq:s6-angular-orth} imply, for every finite
$F\subset\{J_0,J_0+1,\ldots\}$,
\[
 \norm{u_*+\sum_{j\in F}u_j}_{L^p_tL^q_x}
 \le C\left(\norm{P_*g}_{L^2}^2+
             \sum_{j\in F}\norm{P_jg}_{L^2}^2\right)^{1/2}
 \le C\norm g_{L^2}.
\]
To pass to the infinite sum, set
\[
 g_N=P_*g+\sum_{j=J_0}^N P_jg,
 \qquad
 U_N=e^{-it\mathcal D_\nu}g_N
     =u_*+\sum_{j=J_0}^N u_j.
\]
If $N>M\ge J_0$, Lemma~5.3 applied to the finite set
$\{M+1,\ldots,N\}$, with $v_*=0$, gives
\[
\begin{aligned}
 \norm{U_N-U_M}_{L^p_tL^q_x}
 &=\norm{\sum_{j=M+1}^N u_j}_{L^p_tL^q_x}\\
 &\le C_{p,q,J_0}
       \left(\sum_{j=M+1}^N
                    \norm{u_j}_{L^p_tL^q_x}^2\right)^{1/2}\\
 &\le C
       \left(\sum_{j>M}\norm{P_jg}_{L^2}^2\right)^{1/2}.
\end{aligned}
\]
By (5.3), the last expression tends to zero as $M\to\infty$,
uniformly in $N>M$. Thus $(U_N)$ is Cauchy in $L^p_tL^q_x$
and thus it is convergent. Uniqueness of the limit and unitarity of the flow imply that $U_N\rightarrow e^{-it\mathcal{D}_\nu}g$ and thus
\[
 \norm{e^{-it\mathcal D_\nu}g}_{L^p_tL^q_x}
 \le C\norm g_{L^2}
\]
The case $2<q\le3$ is dealt with by standard interpolation: we omit the details.

\begin{comment}
It remains to include $2<r\le3$. Since $r_\nu>3$, choose
\[
 r_*\in(3,\min\{4,r_\nu\}),\qquad q_*=\frac{2r_*}{r_*-2}.
\]
The pair $(q_*,r_*)$ has already been treated. For $2<r\le3$, choose
$\delta\in(0,1)$ such that
$1/r=(1-\delta)/2+\delta/r_*$. For any measurable $u$,
spatial interpolation and integration in time give
\[
 \norm u_{L^{q_*/\delta}_tL^q_x}
 \le \norm u_{L^\infty_tL^2_x}^{1-\delta}
       \norm u_{L^{q_*}_tL^{r_*}_x}^{\delta}.
\]
Apply this to $u=e^{-it\mathcal{D}_\nu}g$ and use unitarity. \begingroup
The interpolation parameter satisfies
\[
 \frac{\delta}{q_*}
   =\delta\Bigl(\frac12-\frac1{r_*}\Bigr)
   =\frac12-\frac1r.
\]
Thus $q_*/\delta=2r/(r-2)$, proving the wave-boundary
estimate at fixed Coulomb energy. This interpolation
keeps $\norm g_2$ on the right throughout. In particular,
it does not interpolate between different data regularities.
\par
\endgroup For every larger $q$, put $q_0=2r/(r-2)$ and choose a fixed
Schwartz kernel $k$ whose convolution multiplier $\sqrt{2\pi}\widehat k$ equals
one on the temporal support of $u$, in the convention
\eqref{eq:fourier-conventions}. Since $u=k*_t u$, Young's inequality
in time, applied to $t\mapsto\norm{u(t)}_{L^q_x}$, gives
\[
 \norm u_{L^p_tL^q_x}
 \le C_{a,b,q,r}\norm u_{L^{q_0}_tL^q_x}.
\]
This proves \eqref{eq:s7-unit} for every pair in
\eqref{eq:s1-finite-range}.
\end{comment}
\end{proof}

\subsection{Spectral summation and proof of
Theorem~\ref{thm:s1-mixed}}\label{subsec:spectral-summation}

Proposition~\ref{prop:s6-unit} gives the desired estimate
at a fixed Coulomb energy scale: to prove
Theorem~\ref{thm:s1-mixed}, we must sum over all such scales.
\begingroup
The evolved spectral pieces occupy corresponding dyadic
temporal frequency regions. This observation replaces a
distorted spatial Littlewood--Paley argument by a standard
temporal one, while keeping the spatial $L^q_x$ norm intact.
We prove the required mixed-norm synthesis
estimate before applying it to the flow.
\par
\endgroup

\begin{lemma}\label{lem:s7-time-synthesis}
Let $1<p,q<\infty$. Suppose finitely many functions
$v_j\in L^p_tL^q_x$ have temporal Fourier supports in
$\{a2^j\le|\tau|\le b2^j\}$, where $0<a<b<\infty$ are fixed.
Then
\begin{equation}\label{eq:s7-time-synthesis}
 \norm{\sum_jv_j}_{L^p_tL^q_x}
 \le C_{a,b,p,q}
 \norm{\big(\sum_j|v_j|^2\big)^{1/2}}_{L^p_tL^q_x}.
\end{equation}
For $p,q\ge2$ the last norm is bounded by
$(\sum_j\norm{v_j}_{L^p_tL^q_x}^2)^{1/2}$.
\end{lemma}

\begingroup
\begin{proof}
Let $F$ be the finite set of indices. Choose a real even
$\phi\in C_c^\infty(\R\setminus\{0\})$ equal to one near
$\{a\le|\tau|\le b\}$, and set $T_j=\phi(2^{-j}D_t)$.
Then $T_jv_j=v_j$, and $T_j$ is self-adjoint.

For any signs $\epsilon_j=\pm1$, the multipliers
$\sum_{j\in F}\epsilon_jT_j$ have uniform Mihlin bounds,
by the bounded overlap of the dyadic supports. Their
convolution kernels also satisfy the uniform
Calder\'on--Zygmund bounds
$|K(t)|\lesssim|t|^{-1}$ and
$|K'(t)|\lesssim|t|^{-2}$.
Scalar multiplier boundedness and Fubini give a bound on
$L^{q'}_tL^{q'}_x$; the Banach-valued convolution theorem
\cite{BCP}, with $B=L^{q'}_x$, then gives
\[
 \left\|\sum_{j\in F}\epsilon_jT_jH
       \right\|_{L^{p'}_tL^{q'}_x}
 \lesssim_{a,b,p,q}\|H\|_{L^{p'}_tL^{q'}_x}.
\]
Khintchine's inequality consequently yields
\[
 \left\|\left(\sum_{j\in F}|T_jH|^2\right)^{1/2}
       \right\|_{L^{p'}_tL^{q'}_x}
 \lesssim_{a,b,p,q}\|H\|_{L^{p'}_tL^{q'}_x}.
\]
Since $T_jv_j=v_j$, self-adjointness, Cauchy--Schwarz in $j$,
and mixed-norm H\"older imply
\[
 \left|\left\langle\sum_{j\in F}v_j,H\right\rangle\right|
 \lesssim
 \left\|\left(\sum_{j\in F}|v_j|^2\right)^{1/2}
       \right\|_{L^p_tL^q_x}
 \|H\|_{L^{p'}_tL^{q'}_x}.
\]
Duality proves \eqref{eq:s7-time-synthesis}. If $p,q\ge2$,
the triangle inequality in $L^{p/2}_tL^{q/2}_x$ gives
\[
 \left\|\left(\sum_{j\in F}|v_j|^2\right)^{1/2}
       \right\|_{L^p_tL^q_x}^{\,2}
 \le \sum_{j\in F}\norm{v_j}_{L^p_tL^q_x}^{\,2}.
\]
\end{proof}
\par
\endgroup

\begin{proof}[Proof of Theorem~\ref{thm:s1-mixed}]
Fix $(p,q)$ in \eqref{eq:s1-finite-range}, put
$s=\frac32-\frac1p-\frac3q$, and let $f\in\Dom(|\Dnu|^s)$.

\smallskip\noindent\emph{Decomposition into energy scales.}
Choose a nonnegative $\chi\in C_c^\infty((1/2,2))$ such that
$\sum_{j\in\mathbb Z}\chi(2^{-j}E)=1$ for $E>0$, and set
\begin{equation}\label{eq:s6-dyadic-data}
 f_j=\chi(2^{-j}|\Dnu|)f,
 \qquad w_j(t)=e^{-it\Dnu}f_j.
\end{equation}
The spectral representation gives $\ker\Dnu=\{0\}$.
Consequently,
\[
 f=\sum_{j\in\mathbb Z}f_j\quad\text{in }L^2_x,
 \qquad
 e^{-it\Dnu}f=\sum_{j\in\mathbb Z}w_j(t)
       \quad\text{in }L^2_x\text{, uniformly in }t.
\]
The spectral theorem also gives
\begin{equation}\label{eq:s7-data-square-sum}
 \sum_{j\in\mathbb Z}2^{2js}\norm{f_j}_2^2
 \lesssim \norm{|\Dnu|^sf}_2^2.
\end{equation}
Indeed, only a bounded number of terms
$\chi(2^{-j}E)$ are nonzero at each $E>0$, and on their
supports $2^j\sim E$.

\smallskip\noindent\emph{Estimate at each scale.}
For $\lambda>0$ let
$\mathcal U_\lambda h(x)=\lambda^{3/2}h(\lambda x)$.
The spectral transform of Section~\ref{sec:preliminaries} satisfies
\[
 \bigl(\mathcal P_\kappa(\mathcal U_\lambda h)\bigr)(E)
 =\lambda^{-3/2}(\mathcal P_\kappa h)(E/\lambda).
\]
Thus dilation preserves the distinguished domain and gives
\begin{equation}\label{eq:s6-covariance}
 e^{-it\Dnu}\mathcal U_\lambda h
   =\mathcal U_\lambda e^{-i\lambda t\Dnu}h.
\end{equation}
Changing variables in the mixed norm yields
\begin{equation}\label{eq:s6-general-scaling}
 \norm{e^{-it\Dnu}\mathcal U_\lambda h}_{L^p_tL^q_x}
 =\lambda^s\norm{e^{-it\Dnu}h}_{L^p_tL^q_x}.
\end{equation}
Now $h_j=\mathcal U_{2^{-j}}f_j$ has Coulomb energy in
$[1/2,2]$ and $\norm{h_j}_2=\norm{f_j}_2$.
Proposition~\ref{prop:s6-unit} and
\eqref{eq:s6-general-scaling} therefore imply, with a
constant independent of $j$,
\begin{equation}\label{eq:s7-scaled}
 \norm{w_j}_{L^p_tL^q_x}
 \le C_{\nu,p,q}\,2^{js}\norm{f_j}_{L^2}.
\end{equation}

\smallskip\noindent\emph{Summation of the evolved pieces.}
Since $f_j$ has Coulomb energy comparable to $2^j$, the
temporal Fourier support of $w_j$ lies in
$\{2^{j-1}\le|\tau|\le2^{j+1}\}$.
Hence Lemma~\ref{lem:s7-time-synthesis} and
\eqref{eq:s7-scaled} give, for every finite $F\subset\mathbb Z$,
\begin{equation}\label{eq:s7-spectral-sum}
 \norm{\sum_{j\in F}w_j}_{L^p_tL^q_x}
 \le C\left(\sum_{j\in F}\norm{w_j}_{L^p_tL^q_x}^2
       \right)^{1/2}
 \le C\left(\sum_{j\in F}2^{2js}\norm{f_j}_{L^2}^2
       \right)^{1/2}.
\end{equation}

To pass to the infinite sum, write
$W_m=\sum_{|j|\le m}w_j$. If $m>n$, apply
\eqref{eq:s7-spectral-sum} to the finite set
$\{j:n<|j|\le m\}$:
\[
 \norm{W_m-W_n}_{L^p_tL^q_x}
 \le C\left(\sum_{n<|j|\le m}
                 2^{2js}\norm{f_j}_{L^2}^2\right)^{1/2}
 \longrightarrow0
 \qquad(n\to\infty),
\]
by \eqref{eq:s7-data-square-sum}. Thus $W_m$ converges in
$L^p_tL^q_x$. On the other hand, the $L^2_x$ convergence
of $\sum_j f_j$ and unitarity show that
\[
 \sup_t\norm{W_m(t)-e^{-it\Dnu}f}_{L^2}
 =\norm{\sum_{|j|\le m}f_j-f}_{L^2}\longrightarrow0.
\]
The two limits agree as space-time distributions, so the
mixed-norm limit is $e^{-it\Dnu}f$. Finally,
\eqref{eq:s7-spectral-sum} and
\eqref{eq:s7-data-square-sum} give
\[
 \norm{e^{-it\Dnu}f}_{L^p_tL^q_x}
 \le C_{\nu,p,q}\norm{|\Dnu|^sf}_{L^2,}
\]
as claimed.
\end{proof}

\subsection{Sharpness of the spatial restriction}
\label{sec:sharpness-consequences}

\begin{proposition}[Sharpness of the spatial threshold]\label{prop:s6-spatial-obstruction}\label{prop:s1-spatial-obstruction}
For $0<|\nu|<1$, the spatial condition $q<q_\nu$ is necessary for
unrestricted estimates with a Coulomb spectral Sobolev norm.
More precisely, there is a nonzero datum supported in one lowest
angular channel and in a compact positive-energy interval such that
\[
 \norm{|\Dnu|^sf}_{L^2}<\infty\quad\text{for every real }s,
 \qquad
 e^{-it\mathcal{D}_\nu}f\notin L^q_{\rm loc}(\R^3)
 \quad\text{for almost every }t,\quad q\ge q_\nu.
\]
 The datum belongs to ordinary $\dot H^s$ in the range \eqref{eq:reverse-range}.
\end{proposition}

\begin{proof}
Fix $0<|\nu|<1$ and put $\gamma=\sqrt{1-\nu^2}\in(0,1)$.
Choose one channel $(\kappa,m)$ in decomposition \eqref{eq:angular-decomposition} with $|\kappa|=1$. Let
$\chi\in C_c^\infty((1,2))$ be nonnegative and nonzero, and define
\[
 f=\mathcal A_{\kappa,m}\mathcal P_\kappa^{-1}
       \begin{pmatrix}\chi\\0\end{pmatrix}
\]
(notice that the claimed Sobolev regularity follows from spectral
localization and Proposition~\ref{prop:sobolev-comparison}).
%The spectral representation gives
%\[
 %\||\Dnu|^sf\|_2^2
  % =\int_1^2 E^{2s}|\chi(E)|^2E^2\dd E<\infty
   %\qquad(s\in\R).
%\]

By \eqref{eq:frobenius}, for sufficiently small $z>0$ we may write
\[
 \Psi_{\kappa,+}(z)=z^{\gamma-1}v+S(z),
 \qquad v=(v_1,v_2)^{\mathsf T}\ne0,
 \qquad |S(z)|\le Cz^\gamma .
\]
Set
\[
 \Phi(\omega)
   =v_1\Phi_{\kappa,m}^{+}(\omega)
     +v_2\Phi_{\kappa,m}^{-}(\omega).
\]
The angular spinors are orthonormal, so $\Phi$ is smooth and
nonzero. Choose $\rho_0>0$ small enough that the preceding
expansion applies to $E\rho$ whenever $E\in[1,2]$ and
$0<\rho<\rho_0$. The inverse Coulomb transform then gives
\[
 e^{-it\Dnu}f(\rho\omega)
    =P(t,\rho,\omega)+Q(t,\rho,\omega),
 \qquad
 P(t,\rho,\omega)=\rho^{\gamma-1}A(t)\Phi(\omega),
\]
where
\[
 A(t)=\int_1^2e^{-itE}E^{\gamma+1}\chi(E)\dd E,
\]
and the remainder satisfies
\[
 |Q(t,\rho,\omega)|\le C\rho^\gamma
 \qquad(t\in\R,\ 0<\rho<\rho_0,\ \omega\in\mathbb S^2).
\]
In particular, for every $1\le p,q\le\infty$ and
$I=[0,1/4]$, the $L^p_t(I;L^q_x)$ norm of $Q$ on
$\{\varepsilon<|x|<\rho_0\}$ is bounded independently of
$\varepsilon>0$.

On the other hand, $0\le tE\le1/2$ for $t\in I$ and
$E\in[1,2]$. Since $\chi\ge0$,
\[
 \operatorname{Re}A(t)
 \ge \cos(1/2)\int_1^2E^{\gamma+1}\chi(E)\dd E
 =:c_0>0
 \qquad(t\in I).
\]
Consequently, for finite $q$ and $1\le p\le\infty$,
\[
 \begin{aligned}
 \|P\|_{L^p_t(I;L^q_x(\varepsilon<|x|<\rho_0))}
 &=
 \|A\|_{L^p(I)}\|\Phi\|_{L^q(\mathbb S^2)}
 \left(\int_\varepsilon^{\rho_0}
            \rho^{2+q(\gamma-1)}\dd\rho\right)^{1/q}\\
 &\ge c
 \left(\int_\varepsilon^{\rho_0}
            \rho^{2+q(\gamma-1)}\dd\rho\right)^{1/q}.
 \end{aligned}
\]
This tends to infinity as $\varepsilon\downarrow0$ exactly when
\[
 q\ge\frac{3}{1-\gamma}=q_\nu.
\]
\begingroup
At $q=q_\nu$, the radial factor is
$\bigl(\log(\rho_0/\varepsilon)\bigr)^{1/q_\nu}$.
For $q_\nu<q<\infty$, it grows as
$\varepsilon^{-(1-\gamma-3/q)}$.
Thus the endpoint failure is logarithmic and the failure
above the endpoint is a power divergence.
\par
\endgroup The triangle inequality, together with the
uniform bound on $Q$, therefore gives
\[
 \|e^{-it\Dnu}f\|_{L^p_t(I;L^q_x)}=\infty
 \qquad(q_\nu\le q<\infty).
\]
Finally, since $\chi$ is compactly supported, $A$ extends
to an entire function with $A(0)>0$, and hence
$A(t)\ne0$ for almost every $t\in\R$.
For every such $t$, the same spatial divergence
argument gives
$e^{-it\Dnu}f\notin L^q_{\rm loc}(\R^3)$
for every finite $q\ge q_\nu$.
The case $q=\infty$ follows as well, since
$\gamma<1$, $\Phi$ is nonzero and the remainder $Q$
is bounded.
\end{proof}

\appendix
\section{Auxiliary results}
\label{app:s5-tools}

\subsection{Compact-frequency operator calculus}\label{subsec:operator-calculus}
We give the compact-frequency kernel and composition estimates
used in Subsections~\ref{subsec:s5-conic}--\ref{subsec:s5-reconstruction}.
The proof below includes the weighted space--time mappings;
for general background on quantization, see \cite{Zworski}.
\begin{definition}[Left quantization and fixed-frequency symbols]
\label{def:s5-symbol-classes}
For a Schwartz spinor $f$, we define the left quantization of a symbol \(a\) by
\[
 \Op(a)f(x)=(2\pi)^{-3}\int_{\R^3}
       e^{ix\cdot\xi}a(x,\xi)\widehat f(\xi)\,\dd\xi.
\]
The symbol $a$ may be scalar, acting componentwise, or
$4\times4$ matrix-valued. We
assume that \(a\) is independent of time. For a
smooth compactly supported space-time spinor $v$, we
use the same notation \(\Op(a)\) to denote the operator acting
on the spatial variable at each fixed time. More precisely,
\begin{equation}\label{eq:s5-time-extension}
 \begin{aligned}
 (\Op(a)v)(t,x)
 &:=\bigl[\Op_x(a)(v(t,\cdot))\bigr](x)\\
 &=\int_{\R^3}K_a(x,y)v(t,y)\,\dd y,
 \end{aligned}
\end{equation}
where
\[
 K_a(x,y)=(2\pi)^{-3}\int_{\R^3}
              e^{i(x-y)\cdot\xi}a(x,\xi)\,\dd\xi.
\]
All mappings involving $X$, $Y$, or $L^2_tH^m_x$ refer to this
extension. Its definition for general inputs in those spaces is
justified below.

Fix an annulus
$\Omega=\{\xi\in\R^3:c_0\le|\xi|\le C_0\}$,
with $0<c_0<C_0<\infty$. For $j\ge0$, let
$\mathsf S_j(\Omega)$ be the class of smooth symbols
$a(x,\xi)$ supported in $\xi\in\Omega$ for every $x$
and such that, for all multi-indices $\alpha,\beta$,
\begin{equation}\label{eq:s5-local-symbols}
 \sup_{x\in\R^3,\xi\in \Omega}
 \langle x\rangle^{j+|\alpha|}
 \bigl|\partial_x^\alpha\partial_\xi^\beta
                         a(x,\xi)\bigr|<\infty.
\end{equation}
Here the norm is absolute value for scalar symbols and
any fixed matrix norm for matrix-valued symbols. We write
$\mathsf S_j$ when the annulus is understood. For a family
depending on the angular scale $L$, 
we say that they belong to \(\mathsf S_j\) uniformly
in \(L\) if the annulus and all the seminorms
in \eqref{eq:s5-local-symbols} can be chosen independently
of \(L\).
\end{definition}

The following lemma records both spatial and space--time bounds.

\begin{lemma}[Compact-frequency operator bounds]
\label{lem:s5-local-operators}
Let $a\in\mathsf S_j$ and $b\in\mathsf S_k$, with $j,k\ge0$.
For every nonnegative integer $m$ and every $N\ge0$,
the kernel of $\Op(a)$ satisfies
\begin{equation}\label{eq:s5-local-kernel}
 \sum_{|\alpha|\le m}|\partial_x^\alpha K_a(x,y)|
 \le C_{m,N}\langle x\rangle^{-j}\langle x-y\rangle^{-N}.
\end{equation}
If $a\in\mathsf S_0$, its spatial operator is bounded on
$L^p_x$ for $1\le p\le\infty$, and its extension
\eqref{eq:s5-time-extension} is bounded on the spaces $X,Y$
defined in \eqref{eq:s3-X}--\eqref{eq:s3-Y}. Moreover,
\begin{align}
 \norm{\Op(a)v}_{L^2_tH^m_x}
 &\le C_{a,m}\norm{\langle x\rangle^{-1}v}_{L^2_tL^2_x}
 \le C_{a,m}\norm v_X,
 &&a\in\mathsf S_1,
 \label{eq:s5-local-S1}\\
 \norm{\Op(a)v}_Y
 &\le C_a\norm{\langle x\rangle^{-2}v}_Y
 \le C_a\norm v_X,
 &&a\in\mathsf S_2.
 \label{eq:s5-local-S2}
\end{align}
We also have the weighted estimate
\begin{equation}\label{eq:s5-local-S3}
 \norm{\Op(c)v}_Y
 \le C_c\norm{\langle x\rangle^{-3}v}_Y,
 \qquad c\in\mathsf S_3.
\end{equation}
Composition gives
\begin{align}
 \Op(a)\Op(b)&=\Op(ab)+\Op(r_1),
                 &r_1&\in\mathsf S_{j+k+1},
                 \label{eq:s5-compose-zero}\\
 \Op(a)\Op(b)&=\Op\Big(ab+\frac1i\nabla_\xi a\cdot\nabla_xb\Big)
                    +\Op(r_2),
                 &r_2&\in\mathsf S_{j+k+2}.
                 \label{eq:s5-compose-one}
\end{align}
Matrix products occur in the displayed order. In particular, for
a smooth compact-frequency scalar multiplier $h(D)$,
\begin{equation}\label{eq:s5-local-commutator}
 [\Op(a),h(D)]
  =\Op\big(i\nabla_\xi h\cdot\nabla_xa\big)+\Op(r),
 \qquad r\in\mathsf S_{j+2}.
\end{equation}
If $\chi_1$ is a fixed smooth annular cutoff,
$z=\chi_1(D)z$, and $V$ is a smooth scalar function with
$|\partial_x^\alpha V|\lesssim_\alpha\langle x\rangle^{-1-|\alpha|}$,
then
\begin{equation}\label{eq:s5-local-potential}
 \Op(a)(Vz)=\Op(aV)z+\Op(r)z,
 \qquad r\in\mathsf S_{j+2}.
\end{equation}
Finally, for $c\in\mathsf S_3$ and the componentwise angular
operator $\Lorb^2=-\Delta_{\mathbb S^2}$ from
\eqref{eq:angular-gradient}, we have the exact identity 
\begin{equation}\label{eq:s5-local-angular}
 \Op(c)\Lorb^2=\Op(c|x\times\xi|^2)+\Op(r),
 \qquad r\in\mathsf S_2.
\end{equation}
All bounds depend only on the fixed frequency annuli, the displayed
exponents, and finitely many symbol seminorms. They are uniform in
$L$ whenever these quantities are uniform in \(L\). 
\end{lemma}

\begin{proof}
\emph{Kernel estimates and the time variable.}
The kernel \(K_a(x,y)\) is given by the inverse Fourier transform of $a(x,\cdot)$
in $x-y$. Differentiating with respect to the output
variable \(x\) produces terms with amplitudes
$(i\xi)^{\alpha-\eta}\partial_x^\eta a(x,\xi)$, where
$\eta\le\alpha$. Since $\xi$ remains in a fixed compact annulus,
integration by parts in $\xi$ proves
\eqref{eq:s5-local-kernel}, including all the indicated output
derivatives.

To keep the order of the space-time norms explicit, set
\[
 \mathcal H=L^2(\R_t;\C^4),\qquad
 F_v(x)=\norm{v(\cdot,x)}_{\mathcal H}.
\]
Tonelli's theorem gives
$\norm{F_v}_{L^2_x(A)}=\norm v_{L^2_tL^2_x(A)}$ for every 
measurable set $A$. Thus, the $X$ and $Y$ norms are obtained
by applying their spatial shell formulas to $F_v$.
Combining Minkowski's integral inequality with the kernel
estimate and 
\[
 \langle x\rangle^{-j}
 \lesssim_j\langle y\rangle^{-j}\langle x-y\rangle^j,
\]
we obtain
\begin{equation}\label{eq:s5-H-valued-kernel}
 \sum_{|\alpha|\le m}
 \norm{\partial_x^\alpha\Op(a)v(\cdot,x)}_{\mathcal H}
 \le C_{a,m,Q}
 \bigl[\kappa_Q*(\langle\cdot\rangle^{-j}F_v)\bigr](x),
 \qquad \kappa_Q(w)=\langle w\rangle^{-Q},
\end{equation}
for any fixed $Q>3$.
The convolution here is only in the spatial variables. In
particular, no interchange of the shell supremum in $X$ with the
time integral is being made.

\smallskip
\emph{Convolution on the shell spaces.}
We now establish the required convolution estimates on the
shell spaces. Let
$B_{-1}=B_1$, $B_n=A_{2^n}$ for $n\ge0$, and
$\rho_{-1}=1$, $\rho_n=2^n$. The repeated occurrence of the unit scale contributes only a bounded multiplicity. If $d_n=\norm v_{L^2_tL^2_x(B_n)}$, then
\[
 \norm v_X \simeq \sup_{n\ge-1}\rho_n^{-1/2}d_n,
 \qquad
 \norm v_Y=\sum_{n\ge-1}\rho_n^{1/2}d_n.
\]
Let $C_{n\ell}$ denote the operator norm of
$\ind_{B_n}(\kappa_Q*)\ind_{B_\ell}$ from
$L^2(B_\ell;\mathcal H)$ to $L^2(B_n;\mathcal H)$.
For comparable scales, Young's inequality gives $C_{n\ell}\le C_Q$.
If the scales differ by a factor of at
least four, the corresponding shells are
separated by a distance comparable to the larger of the two scales.
Cauchy--Schwarz inequality in the spatial variables and scalar kernel
domination then give
\[
 C_{n\ell}\le C_Q\rho_n^{3/2}\rho_\ell^{3/2}
                         \max(\rho_n,\rho_\ell)^{-Q}.
\]
For $Q>3$, the weighted row and column sums of
\((C_{n\ell})\) satisfy
\begin{equation}\label{eq:s5-shell-Schur}
 \sup_n\sum_\ell C_{n\ell}
       \Big(\frac{\rho_\ell}{\rho_n}\Big)^{1/2}<\infty,
 \qquad
 \sup_\ell\sum_n C_{n\ell}
       \Big(\frac{\rho_n}{\rho_\ell}\Big)^{1/2}<\infty.
\end{equation}
Indeed, the separated parts of the first sum are bounded by
\[
 C_Q\rho_n^{1-Q}\sum_{\rho_\ell\le\rho_n/4}\rho_\ell^2
 +C_Q\rho_n\sum_{\rho_\ell\ge4\rho_n}\rho_\ell^{2-Q}
 \le C_Q\rho_n^{3-Q}\le C_Q.
\]
The column sums follow by exchanging the two scales; comparable
scales contribute only a bounded number of terms.
These row and column bounds prove boundedness of convolution on
$X$ and $Y$, respectively. Spatial Young's inequality gives its
$L^p_x$ boundedness for $1\le p\le\infty$.

\smallskip
\emph{The weighted mappings.}
For $a\in\mathsf S_0$, the asserted boundedness on $X$
and $Y$ follows by combining the preceding convolution
estimates with \eqref{eq:s5-H-valued-kernel}.
The scalar kernel bound gives the spatial $L^p_x$ assertion.
For $a\in\mathsf S_1$, spatial Young's inequality applied to
\eqref{eq:s5-H-valued-kernel} yields
\[
 \norm{\Op(a)v}_{L^2_tH^m_x}
 \lesssim_{a,m}\norm{\langle x\rangle^{-1}v}_{L^2_tL^2_x}.
\]
The definition of $X$ gives
$\norm v_{L^2_tL^2_x(A_R)}\le R^{1/2}\norm v_X$. Hence
\begin{align*}
 \norm{\langle x\rangle^{-1}v}_{L^2_tL^2_x}^2
 &\lesssim \norm v_{L^2_tL^2_x(B_1)}^2
       +\sum_{R\in\mathcal R}R^{-2}
                              \norm v_{L^2_tL^2_x(A_R)}^2\\
 &\lesssim
       \Bigl(1+\sum_{n\ge0}2^{-n}\Bigr)\norm v_X^2.
\end{align*}
This proves \eqref{eq:s5-local-S1}. Similarly,
\begin{align*}
 \norm{\langle x\rangle^{-2}v}_Y
 &\lesssim \norm v_{L^2_tL^2_x(B_1)}
       +\sum_{R\in\mathcal R}R^{1/2}R^{-2}
                              \norm v_{L^2_tL^2_x(A_R)}\\
 &\lesssim
       \Bigl(1+\sum_{n\ge0}2^{-n}\Bigr)\norm v_X.
\end{align*}
Combining this estimate with the boundedness of convolution
on \(Y\) establishes \eqref{eq:s5-local-S2}. Taking $j=3$ in
\eqref{eq:s5-H-valued-kernel} proves \eqref{eq:s5-local-S3}.
The time integrability in these statements is supplied by the
input norm; spatial decay makes the shell contributions summable.
In particular, no temporal frequency localization is needed.

\smallskip
\emph{Composition.}
Let $k_a(x,h)=K_a(x,x+h)$. Direct substitution gives the exact
left symbol
\[
 (a\#b)(x,\xi)=\int_{\R^3}k_a(x,h)e^{ih\cdot\xi}
                              b(x+h,\xi)\,\dd h.
\]
The zeroth and first moments of the kernel are given by
\[
 \int k_a(x,h)e^{ih\cdot\xi}\,\dd h=a(x,\xi),
 \qquad
 \int h_\ell k_a(x,h)e^{ih\cdot\xi}\,\dd h
       =\frac1i\partial_{\xi_\ell}a(x,\xi).
\]
Taylor expansion of $b(x+h,\xi)$ at $x$ through degree zero or
one therefore gives the principal terms in
\eqref{eq:s5-compose-zero}--\eqref{eq:s5-compose-one}.
The integral remainder after degree $\ell-1$, for $\ell=1,2$,
contains $\ell$ spatial derivatives of $b$ and a monomial of
degree $\ell$ in $h$. Moreover, for each multi-index \(\alpha\), the kernel satisfies
the pointwise estimate
\[
 |\partial_x^\alpha k_a(x,h)|
 \le C_{\alpha,N}\langle x\rangle^{-j-|\alpha|}
                         \langle h\rangle^{-N}.
\]
Applying the inequality
\[
 \langle x+\theta h\rangle^{-d}
 \lesssim_d\langle x\rangle^{-d}\langle h\rangle^d,
 \qquad d\ge0,\quad 0\le\theta\le1,
\]
to the Taylor remainders, we obtain
\[
 |\partial_x^\alpha\partial_\xi^\beta r_\ell(x,\xi)|
 \le C_{\alpha,\beta}
       \langle x\rangle^{-j-k-\ell-|\alpha|},
 \qquad \ell=1,2.
\]
All factors of $h$ introduced by differentiation are absorbed
by the rapid decay of the kernel. The exact integral also shows that the
remainders are supported in the frequency annulus associated with the input
symbol $b$.
This proves the two composition formulas with the stated matrix
order.

\smallskip
\emph{The specialized formulas.}
For a scalar multiplier $h$, one has $a\#h=ah$ exactly, whereas
\[
 h\#a=ha+\frac1i\nabla_\xi h\cdot\nabla_xa+r_2.
\]
Subtracting these identities yields \eqref{eq:s5-local-commutator}. In particular, the commutator term has coefficient $-i^{-1}=i$.

We also use the localized version of this identity for the half-wave multiplier.
If $a\in\mathsf S_j$ and $v=\chi_1(D)v$, then
\begin{equation}\label{eq:s5-localized-commutator}
 \chi_1(D)[\Op(a),\sigma|D|]v
 =\chi_1(D)\Bigl[
   \Op(i\sigma\omega\cdot\nabla_xa)v+\Op(r)v
             \Bigr],
 \qquad r\in\mathsf S_{j+2},
 \quad \omega=\xi/|\xi|.
\end{equation}
Choose $h\in C_c^\infty(\mathbb R^3)$ such that
$h(\xi)=\sigma|\xi|$ in a neighborhood of both
$\operatorname{supp}\chi_1$ and the input-frequency support
of $a$. The input identity $v=\chi_1(D)v$ and the output
cutoff $\chi_1(D)$ imply
\[
 \chi_1(D)[\Op(a),\sigma|D|]v
       =\chi_1(D)[\Op(a),h(D)]v.
\]
Moreover, $\nabla_\xi h=\sigma\omega$ on the support of $a$, so
\eqref{eq:s5-local-commutator} proves
\eqref{eq:s5-localized-commutator}.

For the potential term, $V\chi_1\in\mathsf S_1$ and
\eqref{eq:s5-compose-zero} give the operator identity
\[
 \Op(a)V\chi_1(D)
   =\Op(aV)\chi_1(D)+\Op(r),
 \qquad r\in\mathsf S_{j+2}.
\]
Applying it to $z=\chi_1(D)z$ proves
\eqref{eq:s5-local-potential}.

Finally, recall that
\[
 \Lorb^2=-|x|^2\Delta+(x\cdot\nabla)^2+x\cdot\nabla,
 \qquad
 p(x,\xi)=|x\times\xi|^2+2i\,x\cdot\xi
\]
is its exact left symbol. Since $p$ is quadratic in $x$, the composition formula terminates
after the second-order term and gives
\[
 c\#p=cp+\frac1i\sum_\ell
       \partial_{\xi_\ell}c\,\partial_{x_\ell}p
       -\frac12\sum_{\ell,m}
       \partial_{\xi_\ell\xi_m}c\,\partial_{x_\ell x_m}p.
\]
After subtracting $c|x\times\xi|^2$, the remaining terms are
$2ic\,x\cdot\xi$ and the two derivative sums. For
$c\in\mathsf S_3$, the first two contributions lie in
$\mathsf S_2$, since $\partial_xp=O(\langle x\rangle)$
on the fixed annulus; the last lies in
$\mathsf S_3\subset\mathsf S_2$, since $\partial_x^2p$ is bounded.
All differentiated estimates and the compact frequency support
are preserved. This proves \eqref{eq:s5-local-angular}.

\smallskip
\emph{Extension to the shell spaces.}
The kernel estimates above define the operators directly
on $X$ and $Y$, with the stated bounds.
Moreover, the symbols under consideration define continuous
operators on $\mathcal S'$, so the composition identities
extend to tempered distributions and hence to the inputs
considered here. In the potential identity, the right
cutoff $\chi_1(D)$ is retained at the operator level
before imposing $z=\chi_1(D)z$.

\end{proof}

{\bf Declaration of generative AI and AI-assisted
technologies in the manuscript preparation process.} During the preparation of this work, the authors used
ChatGPT (OpenAI) to assist in exploring alternative formulations and proofs,  reviewing mathematical arguments and improving the presentation
of the manuscript. The authors independently verified the mathematical
arguments, reviewed and edited the resulting content,
and take full responsibility for the final manuscript.

\end{document}